\documentclass[11pt]{amsart}
\usepackage[a4paper,margin=25mm]{geometry}
\usepackage[T1]{fontenc}
\usepackage{lmodern}
\usepackage{amssymb,amsmath,amsthm,mathtools}
\usepackage[shortlabels]{enumitem}
\usepackage{microtype,needspace,booktabs,array}
\usepackage[dvipsnames]{xcolor}
\usepackage{tikz}
\usetikzlibrary{decorations.pathmorphing,arrows.meta,fit}
\definecolor{darkblue}{rgb}{0,0,0.6}
\usepackage[colorlinks=true,linkcolor=darkblue,citecolor=darkblue,urlcolor=darkblue]{hyperref}
\newcommand{\Z}{\mathbb Z}
\newcommand{\C}{\mathbb C}
\newcommand{\R}{\mathbb R}
\newcommand{\F}{\mathbb F}
\newcommand{\Q}{\mathbb Q}
\newcommand{\Si}{\mathcal S}
\newcommand{\HH}{S^2\times S^2}
\newcommand{\Hyp}{\mathbb H}
\newcommand{\Qm}{\mathcal Q}
\newcommand{\eps}{\varepsilon}
\DeclareMathOperator{\im}{im}
\DeclareMathOperator{\coker}{coker}

\DeclareMathOperator{\Aut}{Aut}

\DeclareMathOperator{\Sq}{Sq}

\usepackage[capitalize,noabbrev]{cleveref}
\newtheorem{theorem}{Theorem}[section]
\newtheorem{proposition}[theorem]{Proposition}
\newtheorem{lemma}[theorem]{Lemma}
\newtheorem{corollary}[theorem]{Corollary}
\newtheorem{maintheorem}{Theorem}

\newtheorem{maincorollary}[maintheorem]{Corollary}
\theoremstyle{definition}

\newtheorem{example}[theorem]{Example}
\theoremstyle{remark}
\newtheorem{remark}[theorem]{Remark}
\numberwithin{equation}{section}
\setlist[enumerate]{label=(\roman*),leftmargin=*}

\crefname{maintheorem}{Theorem}{Theorems}
\Crefname{maintheorem}{Theorem}{Theorems}
\crefname{maincorollary}{Corollary}{Corollaries}
\Crefname{maincorollary}{Corollary}{Corollaries}
\makeatletter
\@namedef{subjclassname@2020}{\textup{2020} Mathematics Subject Classification}
\makeatother

\title[Stably free modules and stabilisation depth]{Stably free modules and stabilisation depth\\
of $2$-complexes and $4$-manifolds}

\author{John Nicholson}

\address{Max Planck Institute for Mathematics, Vivatsgasse 7, 53111 Bonn, Germany}
\email{math@johnnynicholson.co.uk}

\begin{document}
\begin{abstract}
By work of Wall and Gompf, homeomorphic closed oriented smooth $4$-manifolds are diffeomorphic after sufficiently many stabilisations by $S^2\times S^2$.
Wall's stabilisation problem asks whether a single stabilisation always suffices.
We give a negative answer to the corresponding question for arbitrary stably diffeomorphic pairs: for every $k\ge2$, we construct closed oriented smooth $4$-manifolds which are diffeomorphic after $k$ stabilisations but not even homotopy equivalent after $k-1$.

Our construction produces such a pair of $4$-manifolds from any complex vector bundle over a compact Hausdorff space $T$ which is trivial after stabilising with $k$ copies of the trivial line bundle but not $k-1$. 
From its stably free module of sections $P$ over $R=C(T,\C)$, we construct a ring homomorphism $\Z G\to R$ and a pair of finite presentations of $G$ such that $P$ and a free module of the same rank are isomorphic to the images of $R\otimes_{\Z G}\pi_2(X)\to H_2(X;R)$ for the two presentation $2$-complexes $X$.
These $2$-complexes are homotopy equivalent after wedging with $k$ copies of $S^2$ but not with $k-1$, answering a question of Dyer. The desired $4$-manifolds are the boundaries of smooth regular neighbourhoods of these complexes in $\R^5$.
\end{abstract}
\maketitle

\vspace{-5mm}

\section{Introduction}

Two closed smooth $4$-manifolds $M$ and $N$ are \textit{stably diffeomorphic} if there is a diffeomorphism
$M\#k(\HH)\cong N\#k(\HH)$ for some $k\ge0$. Wall showed that $h$-cobordant simply connected smooth $4$-manifolds are stably diffeomorphic \cite{Wa64}, and Gompf showed more generally that homeomorphic closed oriented smooth $4$-manifolds are stably diffeomorphic \cite{Go84}. Wall's stabilisation problem asks whether $k=1$ always suffices. This is regarded as one of the central problems in $4$-manifold topology \cite[p189 and Problem 4.7]{K3} (see also \cite[\S1.2]{Po26}).
Since stably diffeomorphic $4$-manifolds need not be homeomorphic \cite{KS84}, one can ask more generally whether $k=1$ suffices for arbitrary stably diffeomorphic closed smooth $4$-manifolds \cite[Problem~10B]{BCD+21} (see also \cite[Remark~6.6]{KNV25}).

There is a similar story for finite $2$-complexes, where the stabilisation is $X\mapsto X\vee S^2$. Whitehead showed that finite $2$-complexes with the same fundamental group and Euler characteristic become homotopy equivalent after wedging on sufficiently many copies of $S^2$ \cite[Theorem~13]{Wh39}. Dyer asked whether there exist finite $2$-complexes $X$ and $Y$ such that $X\vee 2S^2\simeq Y\vee 2S^2$ but $X\vee S^2\not\simeq Y\vee S^2$ \cite[Problem~C]{Dy79} (see also \cite[Problem~B2]{Ni26}).
Browning showed that such examples cannot exist with finite fundamental group \cite{Br79a} (see also \cite{HK93a}).

For a finite $2$-complex $X$, let $M(X)$ denote the double of a spin $4$-dimensional thickening of $X$ (see \cite{KS84}). This is a closed oriented smooth $4$-manifold with $\pi_1(M(X))\cong\pi_1(X)$, and $M(X\vee S^2)\cong M(X)\#(\HH)$. Our main result is the following, which resolves both the generalisation of Wall's stabilisation problem and Dyer's question on $2$-complexes.

\begin{maintheorem}\label{thm:main}
For every $k\ge1$, there exist closed oriented smooth $4$-manifolds $M$, $N$ such that
\[
 M\#k(\HH)\cong N\#k(\HH) \quad\text{but}\quad
 M\#(k-1)(\HH)\not\simeq N\#(k-1)(\HH).
\]
Moreover, $M=M(X)$ and $N=M(Y)$ for finite $2$-complexes $X$, $Y$ such that $X\vee kS^2\simeq Y\vee kS^2$ but $X\vee(k-1)S^2\not\simeq Y\vee(k-1)S^2$.
\end{maintheorem}

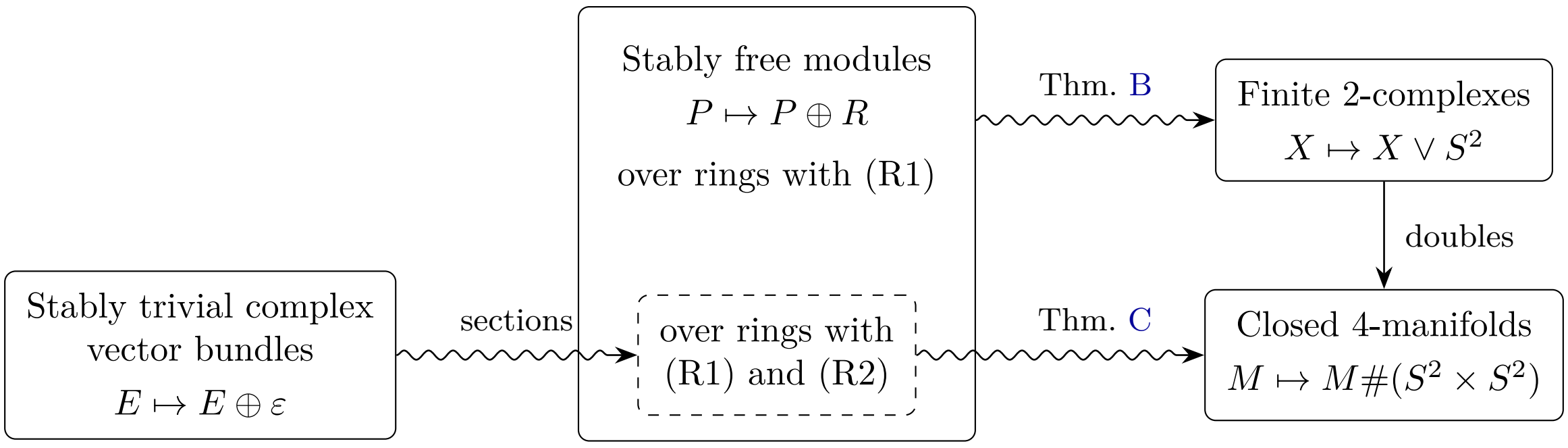
\begin{figure}[t]
\centering
\begin{tikzpicture}[
  every node/.style={font=\small},
  box/.style={draw, rounded corners=3pt, align=center, inner sep=6pt},
  squig/.style={-{Stealth[length=2.2mm]}, line width=.5pt, decorate,
    decoration={snake, amplitude=.45mm, segment length=2.4mm, post length=1.8mm}},
  lab/.style={font=\footnotesize, align=center}]
\node[box] (bun) at (0,-1.1) {Stably trivial complex\\vector bundles\\[3pt]$E\mapsto E\oplus\eps$};
\node[align=center] (m1) at (5.65,1.2) {Stably free modules\\[3pt]$P\mapsto P\oplus R$\\[5pt]over rings with \textup{(R1)}};
\node[box, dashed] (m2) at (5.65,-1.1) {over rings with\\\textup{(R1)} and \textup{(R2)}};
\node[box, fit=(m1)(m2), inner sep=7pt] (mods) {};
\node[box] (cx) at (11.6,1.2) {Finite $2$-complexes\\[3pt]$X\mapsto X\vee S^2$};
\node[box] (mf) at (11.6,-1.1) {Closed $4$-manifolds\\[3pt]$M\mapsto M\#(\HH)$};
\draw[squig] (bun.east) -- node[lab, above=3pt] {sections} (m2.west);
\draw[squig] (mods.east |- cx.west) -- node[lab, above=3pt] {Thm.~\ref{thm:transfer}} (cx.west);
\draw[squig] (m2.east) -- node[lab, above=3pt, pos=.62] {Thm.~\ref{thm:double}} (mf.west);
\draw[-{Stealth[length=2.2mm]}, line width=.5pt] (cx.south) -- node[lab, right=2pt] {doubles} (mf.north);
\end{tikzpicture}
\caption{The passage of examples. Each kind of object is shown with its stabilisation. A squiggly arrow preserves the number of stabilisations needed, and the solid arrow takes a $2$-complex to the double of a thickening. The conditions \textup{(R1)} and \textup{(R2)} on the ring $R$ are stated in \cref{sec:intro-modules,sec:intro-doubles}.}\label{fig:machine}
\end{figure}

The examples are constructed from stably trivial complex vector bundles, using a general method for converting stably free modules into $2$-complexes (see \cref{fig:machine}). Specifically, let $E$ be a complex vector bundle over a compact Hausdorff space and let $\eps$ denote the trivial line bundle. If $E\oplus\eps^k$ is trivial but $E\oplus\eps^{k-1}$ is not, then we construct finite $2$-complexes $X$ and $Y$, and closed oriented smooth $4$-manifolds $M=M(X)$ and $N=M(Y)$, which satisfy the conclusions of \cref{thm:main} for this value of $k$ (\cref{cor:bundles}). Such bundles exist for every $k\ge1$ (\cref{lem:frame-threshold}). This makes explicit an analogy of Kreck \cite{Kr16}, in which the stable classification of complex vector bundles serves as a model for the stable classification of manifolds.

The examples in \cref{thm:main} have a common fundamental group $G = \Gamma\times\Z$, where $\Gamma$ is a torsion-free HNN extension of a free group. The group $G$ has a finite 3-dimensional classifying space.
They are distinguished using invariants which we define in \cref{sec:intro-modules,sec:intro-doubles}. Since the examples have isomorphic second homotopy modules, the $2$-complexes are distinguished by their $k$-invariants \cite{MW50}, and we show that the $4$-manifolds are distinguished by their equivariant intersection forms (\cref{rem:forms}).

\subsection{From stably free modules to \texorpdfstring{$2$}{2}-complexes}\label{sec:intro-modules}
Let $X$ be a finite $2$-complex with $G=\pi_1(X)$, let $R$ be a ring, and let $\alpha:\Z G\to R$ be a ring homomorphism, which is determined by a homomorphism from $G$ to the units of $R$. We write $R_\alpha$ for $R$ regarded as a right $\Z G$-module through $\alpha$. The \textit{spherical image module} of $X$ is
\begin{equation}\label{eq:intro-S}
 \Si_X(R,\alpha)=\im\bigl(R\otimes_{\Z G}\pi_2(X)\longrightarrow H_2(X;R_\alpha)\bigr),
\end{equation}
where the map is induced by the Hurewicz map of the universal cover. For $R=\Z$, this coincides with the group of spherical classes in Hopf's sequence \cite[II.5]{Br82}. It is a homotopy invariant of $X$ (\cref{prop:natural}), and is the kernel of $H_2(X;R_\alpha)\to H_2(G;R_\alpha)$ (\cref{prop:hopf}). The main advantage of the spherical image module is that it need not be a free $R$-module even when $\pi_2(X)$ is a free $\Z G$-module, and so it captures information about the $k$-invariant of $X$ in the more manageable form of an $R$-module (\cref{ex:torus}).

All rings are associative and unital, and modules are left modules unless stated otherwise. We say that $R$ is \textit{generated by its units} if every element is a finite sum of units, and that $R$ is \textit{stably finite} if $UV=I$ implies $VU=I$ for square matrices of every size. For example, every commutative ring is stably finite, and so is every integral group ring by a theorem of Kaplansky \cite{Ka72} (see also \cite[Corollary~3.5]{BF24}). We combine the two conditions as follows.
\begin{itemize}
\item[\textup{(R1)}] The ring $R$ is generated by its units and is stably finite.
\end{itemize}
An $R$-module $P$ is \textit{stably free} if $P\oplus R^k$ is free of finite rank for some $k\ge0$, and its \textit{stabilisation depth} $d(P)$ is the smallest such $k$. Over a stably finite ring, $P$ then has a well-defined rank $r$, where $P\oplus R^k\cong R^{r+k}$. Similarly, if $X$ and $Y$ are finite $2$-complexes with the same fundamental group and Euler characteristic, then their stabilisation depth $d(X,Y)$ is the least $k\ge0$ such that $X\vee kS^2\simeq Y\vee kS^2$, which exists by a theorem of Whitehead \cite[Theorem~13]{Wh39}.

\begin{maintheorem}\label{thm:transfer}
Let $R$ be a ring satisfying \textup{(R1)}, and let $P$ be a stably free $R$-module of rank $r\ge1$ and stabilisation depth $k\ge1$. Then there exist finite $2$-complexes $X$ and $Y$ with the same fundamental group $G$, and a ring homomorphism $\alpha:\Z G\to R$, such that
\[
 \Si_X(R,\alpha)\cong R^r \quad\text{and}\quad \Si_Y(R,\alpha)\cong P.
\]
Moreover, $d(X,Y)=k$.
\end{maintheorem}

We construct $X$ and $Y$ as the presentation $2$-complexes of two presentations of $G$ which are written down from a stable trivialisation of $P$ (see \cref{sec:idea}), and we have that $\pi_2(X)$ and $\pi_2(Y)$ are free $\Z G$-modules of rank $r+k$.

\begin{remark}
(a)
Apart from the mild condition \textup{(R1)}, the ring $R$ is arbitrary and need have nothing to do with groups, yet every stably free $R$-module is recorded by a finite group presentation and can be recovered from it as a homotopy invariant of the presentation $2$-complex. This is a realisation result in the spirit of Wall's D2 problem \cite[Problem~D3]{Wa79} (see \cite{Jo03}, and \cite{Op26,BBMN26} for a recent counterexample), except that here the group is built together with the presentation rather than fixed in advance.

(b)
The two parts of \textup{(R1)} enter at different places. A ring is generated by its units if and only if it is a quotient of an integral group ring, and this is what allows us to write down words. Stable finiteness is used only for the lower bound $d(X,Y)\ge k$. In Appendix \ref{sec:conditions}, we show that \cref{thm:transfer} can fail for rings which are not generated by their units, but that every stably free module of stabilisation depth $k$ over a commutative ring still gives rise to finite $2$-complexes $X$ and $Y$ with $d(X,Y)=k$ (\cref{prop:monic}).
\end{remark}

\subsection{From \texorpdfstring{$2$}{2}-complexes to \texorpdfstring{$4$}{4}-manifolds}\label{sec:intro-doubles}

Suppose $R$ has an involution $a\mapsto a^*$, and call a unit $u$ \textit{unitary} if $u^{-1}=u^*$.
Let $M$ be a closed oriented smooth $4$-manifold with fundamental group $G$ and equivariant intersection form $\lambda_M$ on $\pi_2(M)$.
If $\alpha:\Z G\to R$ sends group elements to unitary units, write $\lambda_{M,\alpha}$ for the extension of $\lambda_M$ to $R\otimes_{\Z G}\pi_2(M)$. Define
\begin{equation}\label{eq:intro-Q}
 \Qm_M(R,\alpha)
   =\left(
      R\otimes_{\Z G}\pi_2(M) / \operatorname{rad}(\lambda_{M,\alpha}), \overline{\lambda}_{M,\alpha}
     \right)
\end{equation}
where the radical $\operatorname{rad}(\lambda_{M,\alpha})$ consists of the elements which pair trivially with every element of $R\otimes_{\Z G}\pi_2(M)$, and $\overline{\lambda}_{M,\alpha}$ is the induced form on the quotient.
It is defined from the pair $(\pi_2(M),\lambda_M)$ alone, without reference to the $k$-invariant of $M$ (see \cref{rem:Q-depends}). 

For a finitely generated projective $R$-module $P$, let $\Hyp(P)$ denote the hyperbolic form on $P$ and its conjugate dual. We say that $R$ is \textit{generated by its unitary units} if every element is a finite sum of unitary units. We require the following conditions.
\begin{itemize}
\item[\textup{(R2)}] The ring $R$ has an involution for which it is generated by its unitary units, and hyperbolic forms over $R$ detect free modules, i.e. if $P$ is a stably free $R$-module and $\Hyp(P) \cong \Hyp(R^m)$ for some $m \ge 0$, then $P \cong R^m$.
\end{itemize}
If $M$ and $N$ are stably diffeomorphic closed smooth $4$-manifolds, then their \textit{stabilisation depth} $d(M,N)$ is the least $k\ge0$ such that $M\#k(\HH)\cong N\#k(\HH)$. We write $d_{\mathrm h}(M,N)$ for the least $k\ge0$ such that $M\#k(\HH)\simeq N\#k(\HH)$, so that $d_{\mathrm h}(M,N)\le d(M,N)$.

\begin{maintheorem}\label{thm:double}
Let $R$ be a ring satisfying \textup{(R1)} and \textup{(R2)}, and let $P$ be a stably free $R$-module of rank $r\ge1$ and stabilisation depth $k\ge1$. Then the $2$-complexes $X$ and $Y$ in \cref{thm:transfer} can be chosen so that $M=M(X)$ and $N=M(Y)$ satisfy
\[
 \Qm_M(R,\alpha)\cong\Hyp(R^r) \quad\text{and}\quad \Qm_N(R,\alpha)\cong\Hyp(P).
\]
Moreover, $d(M,N)=d_{\mathrm h}(M,N)=k$.
\end{maintheorem}

Every stably finite unital complex $C^*$-algebra satisfies \textup{(R1)} and \textup{(R2)} (\cref{L:cstar}), and in particular so does the ring $C(T,\C)$ of continuous functions on a compact Hausdorff space $T$. By Swan's theorem \cite{Sw62}, the stably free modules over $C(T,\C)$ are the modules of sections of stably trivial complex vector bundles $E$ over $T$, and the stabilisation depth of such a module is the least $k$ such that $E\oplus\eps^k$ is trivial. So \cref{thm:transfer,thm:double} apply to every such bundle, and we obtain the following (see \cref{fig:machine}).

\begin{maincorollary}\label[maincorollary]{cor:bundles}
Let $E$ be a complex vector bundle over a compact Hausdorff space, and let $k\ge1$. Suppose that $E\oplus\eps^k$ is trivial but $E\oplus\eps^{k-1}$ is not. Then there exist finite $2$-complexes $X$ and $Y$ with the same fundamental group, with doubles $M=M(X)$ and $N=M(Y)$, such that
\[
 d(X,Y)=d(M,N)=d_{\mathrm h}(M,N)=k.
\]
\end{maincorollary}

The case $k=2$ is carried out explicitly for a bundle over $S^7$ in \cref{sec:example}, and the statement about $2$-complexes also holds for real vector bundles (\cref{rem:real}).

\begin{remark}
Every integral group ring $\Z H$ satisfies \textup{(R1)}, and also the first part of \textup{(R2)}, since group elements are unitary units for the involution induced by $g\mapsto g^{-1}$. So \cref{thm:transfer} applies to every stably free $\Z H$-module $P$ of rank $r\ge1$ and stabilisation depth $k\ge1$, and the conclusions of \cref{thm:double} hold whenever $\Hyp(P\oplus(\Z H)^{k-1})\not\cong\Hyp((\Z H)^{r+k-1})$ (see \cref{P:ringfour}). For example, if $H$ is a free product of trefoil groups, then $\Z H$ has non-free stably free modules which arise as second homotopy modules of finite $2$-complexes with fundamental group $H$ \cite{Ni26}. \cref{thm:transfer} instead realises them as spherical image modules of finite $2$-complexes with free second homotopy modules, whose fundamental group $G$ is no longer $H$.
\end{remark}

\subsection{The idea of the construction} \label{sec:idea}
A stable trivialisation $P\oplus R^k\cong R^{r+k}$ amounts to matrices $A$ and $B$ over $R$, of sizes $k\times(r+k)$ and $(r+k)\times k$, such that
\[
 AB=I_k,\qquad P=\im(\cdot e),\qquad e=I_{r+k}-BA.
\]
We write down one finite presentation $\mathcal P$ of a group $\Gamma$ in which two families of generators, $a_1,\ldots,a_k$ and $c_1,\ldots,c_{r+k}$, can each be expressed in terms of the other. Eliminating the $c_j$ gives a presentation $\mathcal P_1$ with $k$ relators whose Fox matrix evaluates in $R$ to $AB-I_k=0$, while eliminating the $a_i$ gives a presentation $\mathcal P_2$ with $r+k$ relators whose Fox matrix evaluates to $BA-I_{r+k}=-e$. This is possible because every entry of $A$ and $B$ is a sum of units, and the only difference between the two cases is the order of multiplication. The presentation $2$-complexes $X_{\mathcal P_1}$ and $X_{\mathcal P_2}$ are homotopy equivalent and aspherical, so they have no spherical classes at all. But after crossing with a circle and passing to $2$-skeleta, the evaluated Fox matrices reappear as spherical images: $K_{\mathcal P_1}=(X_{\mathcal P_1}\times S^1)^{(2)}$ has spherical image $0$, and $K_{\mathcal P_2}$ has spherical image $P$ (\cref{lem:product}). Moreover each eliminated generator costs one copy of $S^2$ in the product $2$-skeleton (\cref{lem:eliminate}), so that $X=K_{\mathcal P_1}\vee rS^2$ and $Y=K_{\mathcal P_2}$ satisfy $X\vee kS^2\simeq Y\vee kS^2$. The lower bound is a cancellation argument over $R$ (\cref{prop:obstruction}).

\subsection{Relation to earlier work}\label{sec:earlier}
The first examples of homotopically distinct finite $2$-complexes with the same fundamental group and Euler characteristic are due to Dunwoody \cite{Du76} and Metzler \cite{Me76}. In higher dimensions, Hofmann and the author showed that, for all $n\equiv3$ mod $4$, there exist finite $n$-complexes with finite fundamental group which are homotopy equivalent after stabilising with multiple copies of $S^n$, but not after a single stabilisation \cite{HN25}.
Evans constructed relation modules for which cancellation fails after arbitrarily many free summands, using stably free modules over commutative rings \cite{Ev14}. 
To obtain homotopy types, one needs a way of constructing the group together with the presentation, so that arbitrary matrices can be realised, and an invariant of the homotopy type which still sees the module. Our construction grew out of this and of \cite[Section~1.4]{Ni26}, and was inspired by a construction of Lustig \cite{Lu93}.

Previously known examples of stably diffeomorphic $4$-manifolds which are not homotopy equivalent are all doubles of $2$-complexes \cite{KS84, HN26a, HN26b}, and are diffeomorphic after a single stabilisation. In higher dimensions, Conway, Crowley, Powell and Sixt constructed arbitrarily large and infinite families of $4m$-manifolds, for every $m\ge2$, which are stably diffeomorphic but pairwise not homotopy equivalent \cite{CCPS23,CCPS25}, and the examples in \cite{CCPS25} are also diffeomorphic after a single stabilisation.

\medskip

From now on, we assume all CW-complexes and manifolds are connected.

\subsection*{Acknowledgements}
The author was supported by the Max Planck Institute for Mathematics.

\subsection*{Declaration of AI usage and origin of the work}
This work grew out of the author's study of the unstable classification of $2$-complexes \cite{Ni26}. The key idea behind the construction is due to the author, and goes back to an unpublished draft from November 2021 which took the relation modules of Evans \cite{Ev14} and realised them as modules in the twisted homology of $2$-complexes via the construction of Lustig \cite{Lu93}.

The details of the construction were developed with ChatGPT (Astra 6), which was used for mathematical exploration, completing proofs, searching the literature, checking Fox derivative identities, and preparing an initial draft of this manuscript. Claude (Fable 5.2) was used to review and restructure the exposition, audit the proofs, and to simplify some of the arguments. The current version has been extensively rewritten and is the responsibility of the author.

\section{Spherical image modules}\label{sec:invariant}

This section collects what we need about the invariant \eqref{eq:intro-S}: a cellular description, its behaviour under homotopy equivalences and wedges with spheres, its relation to group homology, and three key lemmas which we use in \cref{sec:example,sec:construction}.

\subsection{Definition and naturality}

Let $X$ be a finite $2$-complex with a single vertex and fix lifts and orientations of the cells. The cellular chain complex of the universal cover gives an exact sequence
\begin{equation}\label{eq:extension}
0\longrightarrow L\xrightarrow{i}C_2
 \xrightarrow{d_2}C_1\xrightarrow{d_1}C_0
 \xrightarrow{\epsilon}\Z\longrightarrow0,
\qquad L=\pi_2(X),
\end{equation}
of $\Z G$-modules, in which $C_0$, $C_1$ and $C_2$ are finitely generated free. Exactness at $C_2$ holds since the universal cover is simply connected and has no cells above dimension two, and so the Hurewicz theorem identifies $\pi_2(X)$ with $\ker d_2$ \cite[Sections~2.2 and~4.2]{Ha02}. For a ring homomorphism $\alpha:\Z G\to R$ we define the \textit{spherical image module} of $X$ to be
\begin{equation}\label{eq:S-cellular}
 \Si_X(R,\alpha)=\im(1\otimes i:R\otimes_{\Z G}L\to R\otimes_{\Z G} C_2).
\end{equation}
Since $d_2i=0$, this image lies in $H_2(X;R_\alpha)=\ker(1\otimes d_2)$, and it agrees with \eqref{eq:intro-S}. The point of taking an image is that $1\otimes i$ need not be injective, and the following examples show that the difference matters. When $R=\Z$ and $\alpha$ is the augmentation, we write $\Si_X(\Z)$.

\begin{example}\label{ex:torus}
For a graph or an aspherical $2$-complex, $\Si_X(R,\alpha)=0$, and for $X=\bigvee_r S^2$ it is $R^r$. The torus has $H_2(T^2;\Z)=\Z$ but spherical image zero. A more instructive case is the $2$-skeleton $X=(S^1\times S^1\times S^1)^{(2)}$ of the $3$-torus. The boundary of the top cell identifies $\pi_2(X)$ with $\Z[\Z^3]$, so $\Z\otimes\pi_2(X)=\Z$. But that boundary becomes zero after augmenting to $\Z$, and hence $\Si_X(\Z)=0$. By contrast $\Si_{T^2\vee S^2}(\Z)=\Z$. So two complexes with the same specialised $\pi_2$ can have different spherical images, and the image in \eqref{eq:S-cellular} is what remembers the difference.
\end{example}

The following shows that the isomorphism class of $\Si_X(R,\alpha)$ is an invariant of the pair $(X,\alpha)$, and it is an invariant of $X$ once $\alpha$ is taken up to the action of $\Aut(G)$. The obstruction in \cref{prop:obstruction} applies to all automorphisms at once, and so we will not need to determine this action.

\begin{proposition}\label{prop:natural}
Suppose $f:X\to Y$ is a homotopy equivalence inducing $\varphi:\pi_1(X)\to\pi_1(Y)$. For every ring homomorphism $\alpha:\Z[\pi_1(Y)]\to R$,
\[
 \Si_X(R,\alpha\varphi)\cong\Si_Y(R,\alpha).
\]
Moreover $\Si_{X\vee kS^2}(R,\alpha)\cong\Si_X(R,\alpha)\oplus R^k$.
\end{proposition}

\begin{proof}
A cellular lift of $f$ is semilinear, in the sense that $\widetilde f(gv)=\varphi(g)\widetilde f(v)$. Tensoring with $R$, with the transported right action on the source, therefore gives an $R$-linear chain map. It carries $\pi_2(X)$ to $\pi_2(Y)$, so its map on $H_2$ carries spherical images to spherical images, and a homotopy inverse gives the inverse map. Wedging $k$ spheres adds $(\Z G)^k$ to both $L$ and $C_2$, and the new part of $i$ is the identity. Tensoring and taking images therefore adds $R^k$.
\end{proof}

\subsection{Spherical classes and group homology}
The definition \eqref{eq:intro-S} makes sense for every connected CW-complex $X$ with fundamental group $G$, and \cref{prop:natural} holds in this generality with the same proof. We will need this in \cref{sec:forms} for closed $4$-manifolds.

\begin{proposition}\label{prop:hopf}
Let $X$ be a connected CW-complex with fundamental group $G$, and let $\alpha:\Z G\to R$ be a ring homomorphism. Then the sequence
\[
 R\otimes_{\Z G}\pi_2(X)\longrightarrow H_2(X;R_\alpha)\longrightarrow H_2(G;R_\alpha)\longrightarrow0
\]
is exact. That is, $\Si_X(R,\alpha)$ is the kernel of $H_2(X;R_\alpha)\to H_2(G;R_\alpha)$.
\end{proposition}

\begin{proof}
A classifying space $BG$ can be built from $X$ by attaching $3$-cells along generators of $\pi_2(X)$ and then cells of dimension at least four. Then $H_2(BG,X;R_\alpha)=0$, and $H_3(BG,X;R_\alpha)$ is generated by the $3$-cells, whose boundaries in $H_2(X;R_\alpha)$ are the images of the attaching spheres. So the image of the boundary map $H_3(BG,X;R_\alpha)\to H_2(X;R_\alpha)$ is $\Si_X(R,\alpha)$, and the claim follows from the exact sequence of the pair.
\end{proof}

The sequence continues to the left with a map $H_3(G;R_\alpha)\to R\otimes_{\Z G}\pi_2(X)$ which is determined by the $k$-invariant of $X$ \cite{MW50}; this is the exact sequence of low-degree terms of the Cartan--Leray spectral sequence of the universal cover \cite[Chapter~VII, \S7]{Br82}. In particular, $\Si_X(R,\alpha)$ depends on the $k$-invariant of $X$ and not just on the module $\pi_2(X)$. Our examples will have isomorphic free second homotopy modules but different spherical images.

\subsection{Product and truncation}\label{sec:product}
We now turn to the three lemmas. They are stated for arbitrary presentations, and we begin by fixing conventions. We use left Fox derivatives, characterised by
\[
 \frac{\partial x_i}{\partial x_j}=\delta_{ij},\qquad
 \partial(uv)=\partial u+u\partial v,\qquad
 \partial(u^{-1})=-u^{-1}\partial u
\]
where $u$ and $v$ are elements of the free group $F(x_1,\ldots,x_n)$ (see \cite{Fox53,HAMS93}). For a tuple of words $w=(w_1,\ldots,w_b)$ in letters $h_1,\ldots,h_a$, the corresponding Fox matrix has $b$ rows and $a$ columns, with entry $\partial w_i/\partial h_j$. A boundary map of left modules written as rows is right multiplication by this matrix. 

For a finite presentation $\mathcal P$, we write $X_{\mathcal P}$ for its presentation $2$-complex. Let $\mathcal P$ be a finite presentation with $m$ generators and $q$ relators such that $X_{\mathcal P}$ is aspherical, and let $\Gamma=\pi_1(X_{\mathcal P})$. Because $X_{\mathcal P}$ is aspherical, $\pi_2(X_{\mathcal P})=0$ and its cellular boundary $(\Z\Gamma)^q\to(\Z\Gamma)^m$ is injective; it is right multiplication by the Fox matrix $\partial_{\mathcal P}$ of the relators. For a coefficient map $\beta:\Z\Gamma\to R$ write $\partial_{\mathcal P}(\beta)$ for the evaluated matrix. Now cross with a circle and truncate:
\[
 K_{\mathcal P}=(X_{\mathcal P}\times S^1)^{(2)},\qquad G=\Gamma\times\langle z\rangle.
\]
This is the presentation $2$-complex of the presentation obtained from $\mathcal P$ by adjoining a generator $z$ and the relators $[z,x]$ for every generator $x$ of $\mathcal P$. The $3$-cells we removed are the products of the relator cells of $X_{\mathcal P}$ with the circle, and their boundaries become the second homotopy of $K_{\mathcal P}$.

\begin{lemma}\label{lem:product}
The module $\pi_2(K_{\mathcal P})$ is free of rank $q$ over $\Z G$. Let $\alpha:\Z G\to R$ be the ring homomorphism which restricts to $\beta$ on $\Z\Gamma$ and sends $z$ to $1$. Then
\[
 \Si_{K_{\mathcal P}}(R,\alpha)\cong\im \partial_{\mathcal P}(\beta).
\]
\end{lemma}

\begin{proof}
The full product is an aspherical $3$-complex. Its universal-cover chain complex is the tensor product of the chain complex for $X_{\mathcal P}$ with the two-term complex for the circle. With suitable product-cell orientations the top differential is
\[
 d_3:(\Z G)^q\longrightarrow(\Z G)^q\oplus(\Z G)^m,
 \qquad v\longmapsto\bigl((z-1)v,v\partial_{\mathcal P}\bigr).
\]
It is injective, and its image is $\ker d_2$, since the universal cover of the full product is contractible. Removing the $3$-cells therefore identifies $\pi_2(K_{\mathcal P})$ with its domain and identifies the inclusion into $C_2$ with $d_3$. After changing coefficients and setting $z=1$, the first component vanishes and the second has image $\im \partial_{\mathcal P}(\beta)$, which is precisely the image defining $\Si$. Note that no exactness property of the tensor product is used.
\end{proof}

\subsection{Eliminating generators}
Let $\mathcal P$ be a finite presentation. We say that generators $c_1,\ldots,c_s$ of $\mathcal P$ are \textit{defining generators} if, up to cyclic permutation and inversion, $\mathcal P$ has relators $c_j^{-1}w_j$ for $1\le j\le s$, where the words $w_j$ do not involve $c_1,\ldots,c_s$. To \textit{eliminate} them is to delete the generators $c_j$ and the relators $c_j^{-1}w_j$, and to substitute $w_j$ for $c_j$ in the remaining relators. The complex $K_{\mathcal P}=(X_{\mathcal P}\times S^1)^{(2)}$ is defined as above for every finite presentation $\mathcal P$, whether or not $X_{\mathcal P}$ is aspherical.

\begin{lemma}\label{lem:eliminate}
Let $\mathcal P'$ be the presentation obtained from $\mathcal P$ by eliminating $s$ defining generators. Then $X_{\mathcal P}$ $3$-deforms to $X_{\mathcal P'}$, and $K_{\mathcal P}$ $3$-deforms to $K_{\mathcal P'}\vee sS^2$. In particular, $X_{\mathcal P}\simeq X_{\mathcal P'}$ and $K_{\mathcal P}\simeq K_{\mathcal P'}\vee sS^2$.
\end{lemma}

\begin{proof}
Here a $3$-deformation is a sequence of elementary expansions and collapses in dimensions at most three. It suffices to eliminate one defining generator $c$, with relation $c=w$. Substituting $w$ for $c$ in another relator is a homotopy of its attaching map across the defining $2$-cell, and afterwards the defining $1$--$2$ cell pair can be collapsed; see \cite{Co73, HAMS93}. This gives the first statement.

For the second statement, recall that $K_{\mathcal P}$ is the presentation $2$-complex of the presentation obtained from $\mathcal P$ by adjoining a generator $z$ and the commutators $[z,x]$ for all generators $x$. So it contains the defining relator and the extra relator $[z,c]$. Substituting $w$ for $c$ as before and collapsing the defining pair leaves $K_{\mathcal P'}$ with an additional $2$-cell attached along $[z,w]$. With $[z,g]=zgz^{-1}g^{-1}$, the identities
\[
 [z,gh]=[z,g]g[z,h]g^{-1},\qquad
 [z,g^{-1}]=g^{-1}[z,g]^{-1}g
\]
express $[z,w]$ as a product of conjugates of the old commutator relators and their inverses. Sliding over the corresponding cells clears its attaching word, and a $2$-cell attached along the trivial word is a wedge summand $S^2$. Each such slide is a $2$--$3$ expansion followed by a collapse \cite{Co73}.
\end{proof}

\subsection{The cancellation obstruction}
The lower bounds will all come from the following two statements. The first is a standard property of stably finite rings (see \cite[\S1B]{La99}), and we include the short proof for convenience.

\begin{lemma}\label{lem:finite}
If $R$ is stably finite and $N\oplus R^q\cong R^q$ for a module $N$ and a finite $q$, then $N=0$.
\end{lemma}

\begin{proof}
Under the displayed isomorphism, projection to the free summand gives a surjective endomorphism $f$ of $R^q$ with kernel isomorphic to $N$. The projection has a section, so there is an endomorphism $g$ with $fg=1$. Stable finiteness implies $gf=1$, hence $f$ is injective and $N=0$. For $q=0$ the conclusion is immediate.
\end{proof}

\begin{proposition}\label{prop:obstruction}
Suppose $R$ is stably finite, $X=X_0\vee rS^2$, and $\Si_Y(R,\alpha)\cong P$, where $P\oplus R^m\cong R^{r+m}$ for some $m\ge0$. If $X\vee kS^2\simeq Y\vee kS^2$, then $P\oplus R^k$ is free.
\end{proposition}

\begin{proof}
Let $\varphi$ be the fundamental-group isomorphism induced by a hypothetical equivalence. \cref{prop:natural} gives
\[
 N\oplus R^{r+k}\cong P\oplus R^k,
 \qquad N=\Si_{X_0}(R,\alpha\varphi).
\]
Adding $R^m$ to both sides gives $N\oplus R^{r+k+m}\cong R^{r+k+m}$. \cref{lem:finite} forces $N=0$. The previous isomorphism then makes $P\oplus R^k$ free. The argument places no condition on $\varphi$.
\end{proof}

\section{A worked example: two stabilisations over \texorpdfstring{$S^7$}{S7}}\label{sec:example}

This section carries out the construction in the smallest interesting case, with every word written out. It uses only the lemmas of \cref{sec:invariant}, and the general construction in \cref{sec:construction} follows the same steps.

The input is a rank-two complex bundle $E$ over $S^7$ which becomes trivial after adding two trivial lines but not after one. Wedging one sphere onto our complexes adds one trivial line to $E$, so a homotopy equivalence at that stage would produce a frame of a rank-three bundle which has none. We first construct $E$, then the two complexes, and then count spherical classes on each side.

\subsection{A bundle which needs two trivial lines}\label{sec:example-bundle}
Write a point of $S^7$ as a unit row $v=(v_1,v_2,v_3,v_4)$ in $\C^4$. For the standard Hermitian inner product the two rows
\[
 v,\qquad jv=(-\bar v_2,\bar v_1,-\bar v_4,\bar v_3)
\]
are orthonormal. Their common orthogonal complement is a complex rank-two bundle $E$. Write $\eps$ for the trivial complex line bundle, $R=C(S^7,\C)$ and $P=\Gamma(E)$ for the $R$-module of its sections. The row $jv$ spans a trivial line in $v^\perp$, so
\begin{equation}\label{eq:example-bundle}
 E\oplus\eps\cong v^\perp,\qquad E\oplus\eps^2\cong\eps^4 .
\end{equation}

\begin{lemma}\label{L:bott}
The module $P\oplus R$ is non-free and $P\oplus R^2\cong R^4$.
\end{lemma}

\begin{proof}
A frame of $v^\perp$ could be orthonormalised and appended to $v$ as the remaining three rows of a unitary matrix depending continuously on $v$. This would be a section of the fibre bundle $U(3)\to U(4)\xrightarrow{q}S^7$, where $q$ takes the first row. Then $q_*\colon\pi_7(U(4))\to\pi_7(S^7)$ would be onto, and so the boundary map $\partial\colon\pi_7(S^7)\to\pi_6(U(3))$ would vanish. But $\pi_6(U(4))=\pi_6(U)=0$ by Bott periodicity, so $\partial$ is onto, and $\pi_6(U(3))\cong\Z/6$ \cite{Bo58}. Thus $v^\perp$ has no frame, that is, $E\oplus\eps$ is not trivial. By the bundle--module correspondence \cite{Sw62}, \eqref{eq:example-bundle} gives both assertions.
\end{proof}

\subsection{Two matrices and the words which realise them}
Set $u_j=\bar v_j/\sqrt{2}$ and take
\begin{equation}\label{eq:example-matrices}
 B=\begin{pmatrix}
 u_1&-\bar u_2\\ u_2&\bar u_1\\
 u_3&-\bar u_4\\ u_4&\bar u_3
 \end{pmatrix},\qquad A=2B^* .
\end{equation}
The columns of $\sqrt{2}B$ are $v^*$ and $(jv)^*$. Thus $AB=I_2$, and $P$ is the kernel of right multiplication by $B$ on $R^4$. The matrix $e=I_4-BA$ projects onto this kernel. We will realise $AB-I_2=0$ and $BA-I_4=-e$ as the cellular boundary matrices of two presentations after changing coefficients to $R$.

We need eight letters $x_j,y_j$, $1\leq j\leq4$, whose values are unitary functions. The idea is simple: if $0<|w-1|<2$, then $w-1$ is the sum of two complex numbers of modulus one, and these can be chosen to depend continuously on $w$. Explicitly, for $|w|\leq 1/\sqrt{2}$ set $q=w-1$, $d=|q|$ and
\[
 \xi_\pm(w)=\frac{q}{d}
       \left(\frac{d}{2}\pm i\sqrt{1-\frac{d^2}{4}}\right).
\]
Since $0<d<2$, these are continuous, have modulus one and sum to $w-1$. Give $x_j,y_j$ the values $\xi_+(u_j),\xi_-(u_j)$, respectively. Then $1+x_j+y_j$ has value $u_j$ and $1+x_j^{-1}+y_j^{-1}$ has value $\bar u_j$.

For a further letter $h$ with value one put
\[
 N_j^\pm(h)=h(x_j^{\pm1} h x_j^{\mp1})(y_j^{\pm1} h y_j^{\mp1}).
\]
The left Fox derivative obeys $\partial(uv)=\partial u+u\partial v$ and $\partial_h h=1$ \cite{Fox53}. All three factors of $N_j^\pm(h)$ have value one, so their evaluated $h$-derivatives add to the value of $1+x_j^{\pm1}+y_j^{\pm1}$. The derivatives in the conjugating letters vanish after evaluation. Give the letters $a_1,a_2$ and $c_1,\ldots,c_4$ value one and form the words
\[
\begin{aligned}
 V_1&=N_1^+(a_1)N_2^-(a_2)^{-1},&
 V_2&=N_2^+(a_1)N_1^-(a_2),\\
 V_3&=N_3^+(a_1)N_4^-(a_2)^{-1},&
 V_4&=N_4^+(a_1)N_3^-(a_2).
\end{aligned}
\]
Taking one row of derivatives for each $V_j$ gives $B$. For example, the $a_1$-derivative of $V_1$ evaluates to $u_1$ and its $a_2$-derivative to $-\bar u_2$, which is the first row of $B$. To obtain $A$, take
\[
\begin{aligned}
 W_1&=\bigl(N_1^-(c_1)N_2^-(c_2)N_3^-(c_3)N_4^-(c_4)\bigr)^2,\\
 W_2&=\bigl(N_2^+(c_1)^{-1}N_1^+(c_2)
             N_4^+(c_3)^{-1}N_3^+(c_4)\bigr)^2 .
\end{aligned}
\]
The change of sign in the superscripts conjugates the coefficients, the inverse factors supply the two minus signs, and squaring doubles each derivative, so the rows in the $c_j$ are those of $2B^*$.

\subsection{Two presentations of one group}
Let $\mathbf u$ denote the eight letters $x_j,y_j$. Give a stable letter $\tau$ value one, and form the presentation
\begin{equation}\label{eq:example-common}
 \mathcal P=\langle\mathbf u,\tau,a_1,a_2,c_1,\ldots,c_4\mid
 c_j=V_j(a),\quad \tau a_i\tau^{-1}=W_i(c)\rangle .
\end{equation}
Denote its group by $\Gamma$. All the relations respect the assigned values, which therefore define $\beta:\Z\Gamma\to R$. Eliminating the $c_j$ gives a presentation $\mathcal P_1$ with two relators $a_i^{-1}\tau^{-1}W_i(V(a))\tau$. Eliminating the $a_i$ instead gives a presentation $\mathcal P_2$ with four relators $c_j^{-1}V_j(\widehat W(c))$, where $\widehat W_i(c)=\tau^{-1}W_i(c)\tau$. Both are obtained from $\mathcal P$ by eliminating defining generators, so $X_{\mathcal P_1}\simeq X_{\mathcal P_2}$ by \cref{lem:eliminate}.

The presentation $\mathcal P_1$ displays $\Gamma$ as an HNN extension of $F(\mathbf u,a_1,a_2)$, free of rank ten. One map from the free edge group of rank two includes the basis elements $a_1,a_2$. To check the other map, which sends these to $W_1(V),W_2(V)$, count exponents of the $a_i$ before assigning coefficient values. Every $N_j^\pm(h)$ has exponent sum three in $h$. Thus the exponent matrices of $V$ and $W$ in their respective active letters are
\[
 B_0=3\begin{pmatrix}1&-1\\1&1\\1&-1\\1&1\end{pmatrix},
 \qquad 2B_0^t,\qquad 2B_0^tB_0=72I_2 .
\]
The last matrix gives the exponent sums for $W_i(V)$. Their images in the abelianisation are independent. Hence the free subgroup they generate has rank two, by Nielsen--Schreier, and they are a free basis since finitely generated free groups are Hopfian \cite[Chapter~I]{LS77}. Both edge maps are injective. The graph of spaces with these roses as vertex and edge spaces is $X_{\mathcal P_1}$, so $X_{\mathcal P_1}$ is aspherical \cite[\S1.B]{Ha02}. The same holds for $X_{\mathcal P_2}$. Also $\Gamma$ is torsion-free, since any element of finite order in its action on the Bass--Serre tree fixes a vertex with free stabiliser.

The evaluated Fox matrices can now be read directly from the two lists of relators. The chain rule gives $AB$ for $W(V)$ and $BA$ for $V(\widehat W)$, since conjugation by $\tau$ evaluates to the identity. The initial inverse letters subtract the identity matrix. All derivatives in $\mathbf u$ and $\tau$ vanish after evaluation, as the conjugated words have value one. With those columns first,
\begin{equation}\label{eq:example-boundaries}
 \partial_{\mathcal P_1}(\beta)=(0\mid AB-I_2)=0,\qquad
 \partial_{\mathcal P_2}(\beta)=(0\mid BA-I_4)=(0\mid-e).
\end{equation}

\subsection{Counting the sphere wedges}
Let $K_{\mathcal P_1}$ and $K_{\mathcal P_2}$ be as in \cref{sec:product}. Both have fundamental group $G=\Gamma\times\langle z\rangle$, where $z$ generates the circle factor. Extend $\beta$ to $\alpha:\Z G\to R$ by $\alpha(z)=1$.

\begin{proposition}\label{P:twostep}
The finite complexes $X=K_{\mathcal P_1}\vee2S^2$ and $Y=K_{\mathcal P_2}$ satisfy
\[
 X\not\simeq Y,\qquad X\vee S^2\not\simeq Y\vee S^2,\qquad
 X\vee2S^2\simeq Y\vee2S^2 .
\]
The last equivalence is a $3$-deformation. Both complexes have second homotopy module $(\Z G)^4$.
\end{proposition}

\begin{proof}
By \cref{lem:product} and \eqref{eq:example-boundaries}, we have
\[
 \Si_{K_{\mathcal P_1}}(R,\alpha)=0,\qquad \Si_Y(R,\alpha)\cong P ,
\]
and $\pi_2(K_{\mathcal P_1})$ and $\pi_2(K_{\mathcal P_2})$ are free of ranks two and four. Each sphere wedged on adds a free copy of $R$ to the spherical image, and a copy of $\Z G$ to $\pi_2$. In particular $\Si_X(R,\alpha)\cong R^2$, and the two second homotopy modules have rank four.

For the lower bound, suppose that $X\vee S^2\simeq Y\vee S^2$. The ring $R$ is commutative and hence stably finite, so \cref{prop:obstruction} shows that $P\oplus R$ is free, contrary to \cref{L:bott}. In terms of bundles, the three sphere classes on the $X$ side would give a frame of $E\oplus\eps$. An equivalence $X\simeq Y$ would persist after one wedge.

For the upper bound, apply \cref{lem:eliminate} to the common presentation \eqref{eq:example-common}. Eliminating the four $c_j$ gives a $3$-deformation from $K_{\mathcal P}$ to $K_{\mathcal P_1}\vee4S^2$, and eliminating the two $a_i$ gives one to $K_{\mathcal P_2}\vee2S^2$. These are the two complexes in the last equivalence.
\end{proof}

For the closed smooth $4$-manifolds obtained as boundaries of spin $5$-thickenings of $X$ and $Y$, the same slides give a diffeomorphism after taking the connected sum of each with $2(\HH)$. To detect the lower bound on the boundaries themselves, \cref{sec:forms} recovers $E\oplus\eps$ as a definite subbundle of a Hermitian intersection form after one connected sum with $\HH$. \cref{C:twofour} gives the resulting two-step example for closed $4$-manifolds.

\section{Realising a split matrix by two presentations}\label{sec:construction}
This section proves \cref{thm:transfer}. The steps are those of \cref{sec:example}: realise the two matrices of a stable trivialisation as evaluated Fox matrices, assemble two presentations of one group whose boundary matrices become $0$ and $-e$, check that both are aspherical, and apply the lemmas of \cref{sec:invariant}. Two points are new. The entries of the matrices are now arbitrary sums of units, and we have to control the exponent sums of our words in order to keep the presentation $2$-complexes aspherical.

\subsection{Words with prescribed derivatives}
We use the conventions for Fox derivatives fixed in \cref{sec:product}. The first lemma realises a single element of $R$ as an evaluated derivative.

\begin{lemma}\label{lem:entry}
Suppose $b=\sum_{\ell=1}^q n_\ell u_\ell$ in $R$, where $n_\ell\in\Z$ and $u_\ell\in R^\times$. Give auxiliary letters $\gamma_\ell$ the values $u_\ell$, and give $h$ value $1$. Then
\[
 w_b(h)=\prod_{\ell=1}^q\gamma_\ell h^{n_\ell}\gamma_\ell^{-1}
\]
evaluates to $1$, its evaluated $h$-derivative is $b$, and every evaluated auxiliary derivative is zero.
\end{lemma}

\begin{proof}
For every integer $n$, the derivative of $h^n$ evaluates at $h=1$ to $n$. Thus the derivative in $h$ of a conjugate is $n_\ell u_\ell$. Its derivative in the corresponding auxiliary letter is $1-\gamma_\ell h^{n_\ell}\gamma_\ell^{-1}$, which evaluates to zero. Each conjugate evaluates to $1$, so the product rule adds the evaluated derivatives without further factors. The empty product handles $b=0$.
\end{proof}

The words of \cref{lem:entry} have the right evaluated derivatives, but we have no control over their ordinary exponent sums, and these are what decide whether the HNN extensions below have injective edge maps. The following word adjusts exponent sums without changing any evaluated derivative. Introduce a further auxiliary letter $\eta$ with value $-1$, and set
\begin{equation}\label{eq:invisible}
 Z(h)=h\eta h\eta^{-1}.
\end{equation}
Its $h$-derivative evaluates to $1+(-1)=0$ and its $\eta$-derivative evaluates to zero, but its exponent sum in $h$ is two. This works in characteristic two as well, since the evaluated sum is still zero while exponent sums are integers.

\begin{lemma}\label{lem:injectivity}
Let $F$ be a finitely generated free group, and let $v_1,\ldots,v_m$ have linearly independent images in $F^{\mathrm{ab}}\otimes\Q$. Then the map $F_m\to F$ carrying the standard generators to the $v_i$ is injective.
\end{lemma}

\begin{proof}
By the Nielsen--Schreier theorem the subgroup $H=\langle v_i\rangle$ is free \cite[Chapter~I]{LS77}. It is generated by $m$ elements, so its free rank is at most $m$. Its image in $F^{\mathrm{ab}}$ has rank $m$, so its rank is at least $m$. Thus $H$ is free of rank $m$. Composing the surjection $F_m\to H$ with an isomorphism $H\cong F_m$ gives a surjective endomorphism of $F_m$. Finitely generated free groups are Hopfian \cite[Chapter~I]{LS77}, so this endomorphism, and hence the original map, is injective.
\end{proof}

\subsection{A pair of presentations from a split matrix}\label{sec:pair}
Now suppose $P\oplus R^k\cong R^n$ with $n=r+k$. Writing left modules as rows, a stable trivialisation amounts to matrices
\begin{equation}\label{eq:intro-split}
 A\in M_{k,n}(R),\quad B\in M_{n,k}(R),\quad
 AB=I_k,\quad P=\ker(\cdot B).
\end{equation}
The projection $R^n\to R^k$ and its section are $v\mapsto vB$ and $w\mapsto wA$. Since $AB=I_k$,
\begin{equation}\label{eq:idempotent}
 e=I_n-BA,\qquad e^2=e,\qquad eB=0,
 \qquad\im(\cdot e)=\ker(\cdot B)=P.
\end{equation}
For the last equality, $ve$ lies in the kernel, and $vB=0$ implies $ve=v$. The decomposition $v=ve+(vB)A$ is the chosen stable trivialisation.

Assume each entry of $A,B$ is an integer linear combination of units. Introduce active letters $a_1,\ldots,a_k,c_1,\ldots,c_n$, all with value $1$, and finitely many auxiliary letters with the chosen unit values. Include $\eta$ with value $-1$. \cref{lem:entry} gives words $V_j(a)$ and $W_i(c)$ with evaluated Fox matrices
\begin{equation}\label{eq:V-K}
 \mathcal J_aV=B\in M_{n,k}(R),\qquad
 \mathcal J_cW=A\in M_{k,n}(R).
\end{equation}
For instance, take products of the entry words in increasing order of the active index. Auxiliary letters may be repeated or kept distinct; for definiteness we keep them distinct.

\subsubsection*{Making the HNN maps injective}
Let $\Delta_V\in M_{n,k}(\Z)$ and $\Delta_W\in M_{k,n}(\Z)$ be the ordinary exponent-sum matrices of these two tuples, and let $I_{n,k}\in M_{n,k}(\Z)$ have $I_k$ in its first $k$ rows and zero elsewhere. Make the replacements
\begin{equation}\label{eq:correction}
 V_j\longmapsto V_jZ(a_j)^s\ (j\leq k),\qquad
 W_i\longmapsto W_iZ(c_i)^s\ (i\leq k).
\end{equation}
Continue to denote the resulting words by $V_j,W_i$. Equation~\eqref{eq:V-K} is unchanged. The exponent-sum matrix in the $a$-letters of the tuple $W_i(V(a))$ is now
\begin{equation}\label{eq:determinant}
 (\Delta_W+2sI_{n,k}^t)(\Delta_V+2sI_{n,k}).
\end{equation}
Its leading term is $4s^2I_k$, so its determinant is a nonzero integer polynomial of degree $2k$, and one of the integers $1,\ldots,2k+1$ is not a root. We fix such an $s$.

Let $\mathbf u$ denote all auxiliary letters except a new stable letter $\tau$, which has value $1$. Consider the common presentation
\begin{equation}\label{eq:common}
 \mathcal P=\langle\mathbf u,\tau,a_1,\ldots,a_k,c_1,\ldots,c_n
 \mid c_j=V_j(a),\quad \tau a_i\tau^{-1}=W_i(c)\rangle.
\end{equation}
Eliminating the defining generators $c_j$ gives a presentation $\mathcal P_1$ with relators
\begin{equation}\label{eq:C}
 a_i^{-1}\tau^{-1}W_i(V(a))\tau,\qquad 1\leq i\leq k.
\end{equation}
Instead write $a_i=\widehat W_i(c)$, where $\widehat W_i(c)=\tau^{-1}W_i(c)\tau$, and eliminate the $a_i$. This gives a presentation $\mathcal P_2$ with relators
\begin{equation}\label{eq:Cprime}
 c_j^{-1}V_j(\widehat W(c)),\qquad 1\leq j\leq n.
\end{equation}
Both present the group $\Gamma$ of $\mathcal P$.

\begin{lemma}\label{lem:cores}
The presentation $2$-complexes $X_{\mathcal P_1}$ and $X_{\mathcal P_2}$ are homotopy equivalent and aspherical. The indicated unit values define a common coefficient map $\beta:\Z\Gamma\to R$.
\end{lemma}

\begin{proof}
Both presentations are obtained from $\mathcal P$ by eliminating defining generators, so their presentation $2$-complexes are homotopy equivalent to $X_{\mathcal P}$ by \cref{lem:eliminate}.

The presentation $\mathcal P_1$ displays $\Gamma$ as an HNN extension of the free group on $\mathbf u,a_1,\ldots,a_k$. One edge subgroup has basis $a_i$. The other is generated by $W_i(V(a))$, whose exponent sums have nonsingular matrix \eqref{eq:determinant}. \cref{lem:injectivity} makes the second edge map injective. The graph-of-spaces theorem therefore shows that $X_{\mathcal P_1}$ is aspherical \cite[Theorem~1B.11 and Example~1B.13]{Ha02}, and since $X_{\mathcal P_2}\simeq X_{\mathcal P_1}$, both are aspherical. The group $\Gamma$ is also torsion-free: an element of finite order fixes a vertex of the Bass--Serre tree, so it lies in a conjugate of the free vertex group.

Finally, every $V_j$ and $W_i$ evaluates to $1$, so all relations of \eqref{eq:common} hold under the specified values, and $\beta$ is well defined.
\end{proof}

\subsubsection*{The Fox calculation}
For substitution into a word, the left Fox chain rule reads
\[
 \frac{\partial W_i(V)}{\partial a_l}
 =\sum_j\left(\frac{\partial W_i}{\partial c_j}\right)(V)
             \frac{\partial V_j}{\partial a_l}.
\]
After evaluation this is $(AB)_{il}$. The $a_i^{-1}$ in \eqref{eq:C} contributes $-\delta_{il}$; conjugation by $\tau$ has no effect since $\beta(\tau)=1$. The analogous calculation in \eqref{eq:Cprime} gives $BA-I_n$. For an auxiliary letter, the direct derivatives and all substitution terms evaluate to zero; the derivative of the outer $\tau$-conjugation is zero since its inner word has value $1$. Consequently
\begin{equation}\label{eq:core-boundaries}
 \partial_{\mathcal P_1}(\beta)=(\,0\mid AB-I_k\,)=0,\qquad
 \partial_{\mathcal P_2}(\beta)=(\,0\mid BA-I_n\,)=(\,0\mid-e\,).
\end{equation}
The calculation does not use commutativity, and the order of the factors is exactly what distinguishes the two presentations: $\mathcal P_1$ sees $AB$, which is the identity, while $\mathcal P_2$ sees $BA$, which is not.

\subsection{Upper and lower bounds}\label{sec:transfer}
We now pass to product $2$-skeleta and prove \cref{thm:transfer}. Put $G=\Gamma\times\langle z\rangle$ and extend $\beta$ by $\alpha(z)=1$. Define
\begin{equation}\label{eq:XY}
 X=K_{\mathcal P_1}\vee rS^2,\qquad Y=K_{\mathcal P_2}.
\end{equation}
\cref{lem:product,lem:cores}, together with \eqref{eq:core-boundaries}, give
\begin{equation}\label{eq:XY-invariants}
 \Si_X(R,\alpha)\cong R^r,
 \quad\Si_Y(R,\alpha)\cong P,
 \quad\pi_2(X)\cong\pi_2(Y)\cong(\Z G)^n.
\end{equation}

\begin{lemma}\label{lem:upper}
The complexes in \eqref{eq:XY} satisfy $X\vee kS^2\simeq Y\vee kS^2$ by a $3$-deformation.
\end{lemma}

\begin{proof}
Apply \cref{lem:eliminate} to the common presentation \eqref{eq:common}. Eliminating the $n$ defining generators $c_j$ gives a $3$-deformation from $K_{\mathcal P}$ to $K_{\mathcal P_1}\vee nS^2$, and eliminating the $k$ defining generators $a_i$ gives one to $K_{\mathcal P_2}\vee kS^2$. Since $r+k=n$, these are $X\vee kS^2$ and $Y\vee kS^2$.
\end{proof}

\begin{proof}[Proof of \cref{thm:transfer}]
Since $d(P)=k$, there is a stable trivialisation $P\oplus R^k\cong R^{r+k}$. It supplies $A,B$ as in \eqref{eq:intro-split}, and unit generation supplies the finitely many expressions needed in \cref{sec:pair}. Equations \eqref{eq:XY}--\eqref{eq:XY-invariants} give the realisations and the free second homotopy modules, and \cref{lem:upper} gives $X\vee kS^2\simeq Y\vee kS^2$, so that $d(X,Y)\le k$. If $X\vee(k-1)S^2\simeq Y\vee(k-1)S^2$, then $P\oplus R^{k-1}$ would be free by \cref{prop:obstruction}, contradicting $d(P)=k$. Hence $d(X,Y)=k$.
\end{proof}

\begin{remark}\label{rem:finite-entries}
The construction and \cref{lem:upper} apply to any stable trivialisation $P\oplus R^k\cong R^{r+k}$, whether or not $k=d(P)$, and they only need the entries of the chosen $A,B$ to lie in the subring generated by units, not every element of $R$. Only finitely many units occur, even if $R$ is uncountable, and $\alpha$ need not be onto. We need neither a finite presentation of $R$ nor a way of deciding equality in $R$.
\end{remark}

\section{Spherical intersection forms of smooth doubles}\label{sec:forms}

We now pass from $2$-complexes to $4$-manifolds and prove \cref{thm:double}. The upper bound is formal: the moves that make $X\vee kS^2$ and $Y\vee kS^2$ equivalent are $3$-deformations, and these lift to diffeomorphisms of doubles. The lower bound needs more. A homotopy equivalence of doubles no longer comes from an equivalence of spines, and the spherical image of a double is larger than that of its spine. What survives is the intersection form on spherical classes, and the main result of this section, \cref{L:double}, says that on the double of a spine with spherical image $S$ the quotient of this form by its radical is the hyperbolic
form $\Hyp(S)$.

\subsection{Doubles and the upper bound}
Let $W$ be the spin $5$-dimensional handle thickening of a presentation $2$-complex $K$ and orient $M(K)=\partial W$ by the boundary orientation. One can take $W=V\times I$ with corners rounded, where $V$ is a $4$-dimensional thickening with compatible handle framings. Thus $M(K)$ is the smooth double of $V$ \cite[Section~II]{KS84} (see also \cite[Section~11.1]{Ni26}). Relative to $M(K)$, the handles of $W$ have indices $3,4,5$. Consequently $M(K)\to W\simeq K$ induces an isomorphism on $\pi_1$ and a surjection on $\pi_2$. With any coefficients, the spherical image of $M(K)$ therefore maps onto that of $K$.

The boundary connected sum of $W$ with $S^2\times D^3$ is a spin thickening of $K\vee S^2$. Hence $M(K\vee kS^2)\cong M(K)\#k(\HH)$ for $k\geq0$ (see \cite[Section~1.2]{KMN22}). A $3$-deformation between presentation $2$-complexes is realised by generalised Andrews--Curtis moves \cite[pp.~7--8]{Me76}, and these preserve the boundary of the spin $5$-dimensional thickening \cite[Proposition~1.5]{Ma11}. So \cref{lem:upper} gives a diffeomorphism
\[
             M(X)\#k(\HH)\cong M(Y)\#k(\HH).
\]
Thus $d(M(X),M(Y))\le k$. The diffeomorphism can be chosen to preserve orientation, since the involution interchanging the two halves of a smooth double reverses orientation.

\subsection{The form on spherical classes}
Let $R$ be a ring with involution $a\mapsto a^*$, and give $\Z G$ the involution $\bar g=g^{-1}$. A coefficient map $\alpha:\Z G\to R$ respects involutions precisely when each $\alpha(g)$ is unitary. The conjugate dual $Q^\dagger$ of a left $R$-module $Q$ consists of the additive maps $f:Q\to R$ satisfying $f(ax)=f(x)a^*$, with $(af)(x)=af(x)$. For finite projective $Q$ the nonsingular hyperbolic form on $Q\oplus Q^\dagger$ is
\[
 \Hyp(Q)\big((x,f),(y,g)\big)=f(y)+g(x)^*.
\]
The map $(x,f)\mapsto(x,-f)$ identifies this form with its negative.

For a closed oriented $4$-manifold $M$ with fundamental group $G$, let $\lambda_M$ be its equivariant intersection form, linear in the first variable. Specialise $\lambda_M$ to $R\otimes_{\Z G}\pi_2(M)$ by
\[
 \lambda_{M,\alpha}(a\otimes x,b\otimes y) = a\,\alpha(\lambda_M(x,y))\,b^*.
\]
We define $\Qm_M(R,\alpha)$ by taking the quotient by its radical (see \eqref{eq:intro-Q}). The local coefficient intersection pairing $b_M$ on $H_2(M;R_\alpha)$ pulls back to $\lambda_{M,\alpha}$
under the natural map. Consequently, $\Qm_M(R,\alpha)$ is also the form induced by $b_M$ on
\[
 \Si_M(R,\alpha) / \operatorname{rad}\bigl(b_M|_{\Si_M(R,\alpha)}\bigr).
\]

Let $N$ be another closed oriented $4$-manifold and let $\varphi:\pi_1(M)\to\pi_1(N)$ be an isomorphism. We say that $\lambda_M$ and $\lambda_N$ are \textit{isometric up to sign over $\varphi$} if there are an additive bijection $\psi:\pi_2(M)\to\pi_2(N)$ and a sign $\sigma=\pm1$ such that $\psi(gx)=\varphi(g)\psi(x)$ and $\lambda_N(\psi x,\psi y)=\sigma\varphi(\lambda_M(x,y))$ for all $g\in\pi_1(M)$ and $x,y\in\pi_2(M)$. Then $a\otimes x\mapsto a\otimes\psi x$ induces an isometry between $\Qm_M(R,\alpha\varphi)$ and $\sigma\Qm_N(R,\alpha)$. By naturality of Poincar\'e duality, a homotopy equivalence $M\to N$ of degree $\sigma$ inducing $\varphi$ on fundamental groups gives such a $\psi$. Moreover,
\begin{equation}\label{E:addH}
 \Qm_{M\#k(\HH)}(R,\alpha)
     \cong\Qm_M(R,\alpha)\perp\Hyp(R^k).
\end{equation}
Indeed, in the universal cover Mayer--Vietoris identifies the new $\pi_2$ with the old one plus a free $\Z G$-module on the two factor spheres of each summand. Each pair spans a hyperbolic plane orthogonal to the old classes and to the other pairs. These planes remain nonsingular after specialisation.

\begin{lemma}\label{L:double}
Let $K$ be a finite $2$-complex with fundamental group $G$, let $M=M(K)$, and suppose that $\alpha:\Z G\to R$ respects involutions. If $S=\Si_K(R,\alpha)$ is a direct summand of $C_2(K;R_\alpha)$, then $\Qm_M(R,\alpha)\cong\Hyp(S)$.
\end{lemma}

\begin{proof}
Let $W$ be the spin thickening of $K$ with $\partial W=M$, and write $j:M\to W$ for the inclusion. Since $W\simeq K$, we identify the homology and cohomology of $W$ with those of $K$. Put $F=C_2(K;R_\alpha)$, which is a finitely generated free $R$-module, so that $S\subseteq Z\subseteq F$, where $Z=H_2(K;R_\alpha)=\ker d_2$. We compute cohomology with coefficients in $R_\alpha$ using conjugate dual cochains (see \cite[Chapter~2]{Wa99}), so that
\[
 U:=H^2(K;R_\alpha)=\coker\bigl(d_2^\dagger:C_1(K;R_\alpha)^\dagger\to F^\dagger\bigr).
\]
The intersection pairing on $H_2(M;R_\alpha)$ is $b_M(x,y)=\langle D^{-1}x,y\rangle$, where $D:H^2(M;R_\alpha)\to H_2(M;R_\alpha)$ is the Poincar\'e duality isomorphism and $\langle\ ,\ \rangle$ denotes evaluation. It is Hermitian, that is, $b_M(y,x)=b_M(x,y)^*$.

\textit{The exact sequence.} We have $H_3(W;R_\alpha)=0$ since $W\simeq K$, and similarly $H_2(W,M;R_\alpha)\cong H^3(W;R_\alpha)=0$ by Poincar\'e--Lefschetz duality. Duality also identifies $H_3(W,M;R_\alpha)$ with $H^2(W;R_\alpha)=U$ and, up to sign, the boundary map $H_3(W,M;R_\alpha)\to H_2(M;R_\alpha)$ with $D\circ j^*$. So the homology sequence of $(W,M)$ gives an exact sequence
\begin{equation}\label{E:boundary}
 0\longrightarrow U\xrightarrow{\ i\ }H_2(M;R_\alpha)
                  \xrightarrow{\ p\ }Z\longrightarrow0,
\end{equation}
where $i=D\circ j^*$ and $p=j_*$. By the definition of $b_M$, for $[f]\in U$ and $x\in H_2(M;R_\alpha)$ we have
\begin{equation}\label{E:cross}
 b_M(i[f],x)=\langle j^*f,x\rangle=f(px).
\end{equation}
In particular, $b_M(i[f],i[g])=0$ since $p\,i=0$.

\textit{The spherical part.} By \cref{prop:hopf}, $\Si_M(R,\alpha)$ is the kernel of $H_2(M;R_\alpha)\to H_2(G;R_\alpha)$, and similarly for $K$. Since $j$ induces an isomorphism on fundamental groups, the classifying map of $M$ factors through $j$, and so $\Si_M(R,\alpha)=p^{-1}(S)$. Thus \eqref{E:boundary} restricts to an exact sequence $0\to U\to\Si_M(R,\alpha)\to S\to0$. Since $S$ is a direct summand of $F$, it is finitely generated projective, and so $p$ has an $R$-linear section $\theta:S\to\Si_M(R,\alpha)$. Restricting functionals from $F$ to $S$ gives a map $\kappa:U\to S^\dagger$, which is well defined since $d_2$ vanishes on $S$. It is surjective: if $q:F\to S$ is a projection, then $g\circ q$ restricts to $g$ for every $g\in S^\dagger$. By \eqref{E:cross} and the fact that $b_M$ is Hermitian, for $x,y\in S$ and $u,v\in U$ we have
\begin{equation}\label{E:form}
 b_M(\theta x+iu,\theta y+iv)=\delta(x,y)+\kappa(u)(y)+\kappa(v)(x)^*,
 \qquad \delta(x,y)=b_M(\theta x,\theta y).
\end{equation}

\textit{The form $\delta$ is even.} We claim that $\theta$ can be chosen so that
\begin{equation}\label{E:half}
               \delta(x,y)=h(x,y)+h(y,x)^*
\end{equation}
for some sesquilinear form $h$ on $S$. This is where we use that $M$ is spin. Since $R\otimes_{\Z G}\pi_2(M)\to\Si_M(R,\alpha)\to S$ is surjective and $S$ is finitely generated, there are $x_1,\ldots,x_q\in\pi_2(M)$ whose images generate $S$. Let $\sigma:R^q\to\Si_M(R,\alpha)$ send the $i$th basis vector to the image of $1\otimes x_i$. Then $p\sigma:R^q\to S$ is surjective, so it has a section $s$, and we take $\theta=\sigma s$. Let $\Lambda=(\lambda_M(x_i,x_j))$ be the Gram matrix over $\Z G$, so that $b_M(\sigma v,\sigma w)=v\,\alpha(\Lambda)\,w^*$ for row vectors $v,w\in R^q$. Represent $x_i$ by a generic immersion of a sphere. Then $\lambda_M(x_i,x_i)=\mu_i+\bar\mu_i+e_i$, where $\mu_i\in\Z G$ is the sum of the group elements of the double points, counted with sign, and $e_i\in\Z$ is the Euler number of the normal bundle \cite[Theorem~5.2]{Wa99}. Since $e_i\equiv\langle w_2(M),x_i\rangle$ modulo two and $M$ is spin, $e_i$ is even. Hence $\Lambda=H+H^*$, where $H$ is the upper triangular matrix with the entries of $\Lambda$ above the diagonal and with diagonal entries $\mu_i+e_i/2$. Since $\alpha$ respects involutions, $h(x,y)=s(x)\,\alpha(H)\,s(y)^*$ satisfies \eqref{E:half}.

\textit{Conclusion.} For $x\in S$, the functional $h(x,q(-))$ lies in $F^\dagger$ and restricts to $h(x,-)$ on $S$. Replace $\theta(x)$ by $\theta(x)-i[h(x,q(-))]$, which is again an $R$-linear section of $p$. By \eqref{E:form} and \eqref{E:half}, the new section satisfies $\delta=0$. Since every element of $\Si_M(R,\alpha)$ can be written uniquely as $\theta x+iu$, the form on $\Si_M(R,\alpha)\cong S\oplus U$ is now
\[
((x,u),(y,v))\longmapsto \kappa(u)(y)+\kappa(v)(x)^*.
\]
Its radical is $0\oplus\ker\kappa$: an element $(x,u)$ of the radical has $\kappa(u)=0$ and $g(x)=0$ for all $g\in S^\dagger$, since $\kappa$ is surjective, and the conjugate dual of a finitely generated projective module separates points. Hence $\Qm_M(R,\alpha)$ is the induced form on $S\oplus S^\dagger$, which is $\Hyp(S)$.
\end{proof}

\begin{proposition}\label{P:ringfour}
Suppose the entries of $A,B$ in \eqref{eq:intro-split} are integer sums of unitary units. The coefficient map for $X,Y$ in \eqref{eq:XY} can be chosen to respect involutions, with
\[
 \Qm_{M(X)}(R,\alpha)\cong\Hyp(R^r),\qquad
 \Qm_{M(Y)}(R,\alpha)\cong\Hyp(P).
\]
Moreover, $\pi_2(M(X))\cong\pi_2(M(Y))$ as $\Z G$-modules. 

If $R$ is stably finite and the equivariant intersection forms of $M(X)\#(k-1)(\HH)$ and $M(Y)\#(k-1)(\HH)$ are isometric up to sign over an automorphism of $G$, which is the case if these manifolds are homotopy equivalent, then
\[
\Hyp(P\oplus R^{k-1})\cong\Hyp(R^{r+k-1}).
\]
\end{proposition}

\begin{proof}
Choose unitary values for the conjugating letters. By \cref{lem:product} and \eqref{eq:core-boundaries}, the spherical image of $Y$ lies in the coordinates of the active crossed cells. There it is the image of $e=I_n-BA$. Acting by $e$ there and by zero elsewhere gives a projection onto this image. On $X$ the image is the coordinate summand of the $r$ sphere cells. \cref{L:double} applies to both spin doubles. The same proof applies to the presentation of \cref{sec:example}.

For the second homotopy modules, let $K$ be a finite $2$-complex. The map $M(K)\to W\simeq K$ is split by the inclusion of one half of the double, so \eqref{E:boundary} with $R=\Z G$ gives $\pi_2(M(K))\cong\pi_2(K)\oplus H^2(K;\Z G)$. Now $\pi_2(X)\cong\pi_2(Y)\cong(\Z G)^{r+k}$ by \eqref{eq:XY-invariants}, and $H^2(X;\Z G)\oplus(\Z G)^k\cong H^2(Y;\Z G)\oplus(\Z G)^k$ by \cref{lem:upper}, so
\[
 \pi_2(M(X))\cong(\Z G)^r\oplus(\Z G)^k\oplus H^2(X;\Z G)
 \cong(\Z G)^r\oplus(\Z G)^k\oplus H^2(Y;\Z G)\cong\pi_2(M(Y)).
\]

For the last statement, suppose the two forms are isometric up to sign over an automorphism $\varphi$ of $G$. As explained before \eqref{E:addH}, the forms $\Qm(R,\alpha\varphi)$ of $M(X)\#(k-1)(\HH)$ and $\Qm(R,\alpha)$ of $M(Y)\#(k-1)(\HH)$ are then isometric up to sign. By \eqref{E:addH}, applied with $\alpha\varphi$ to $M(X)=M(K_{\mathcal P_1})\#r(\HH)$ and with $\alpha$ to $M(Y)$, this is an isometry
\[
 \Qm_0\perp\Hyp(R^{r+k-1})\cong\pm\Hyp(P\oplus R^{k-1}),
 \qquad \Qm_0=\Qm_{M(K_{\mathcal P_1})}(R,\alpha\varphi).
\]
Add $\Hyp(R^k)$ and forget the pairings. Since $P\oplus R^k\cong R^{r+k}$, the underlying module $N_0$ of $\Qm_0$ satisfies $N_0\oplus R^{2(r+2k-1)}\cong R^{2(r+2k-1)}$. \cref{lem:finite} gives $N_0=0$, so $\Hyp(R^{r+k-1})\cong\pm\Hyp(P\oplus R^{k-1})$. Finally, the sign can be dropped, because $(x,f)\mapsto(x,-f)$ identifies every hyperbolic form with its negative. This proves the proposition.
\end{proof}

\subsection{Recovering a vector bundle}\label{sec:recover}
An isometry of hyperbolic forms $\Hyp(P)\cong\Hyp(Q)$ does not necessarily imply that there is an isomorphism of the underlying modules $P\cong Q$. For rings of continuous functions it does, and the reason is easy to see geometrically. For $R=C(T,\C)$ on a compact Hausdorff space, a Hermitian metric $g$ on a complex vector bundle identifies the positive and negative summands of the hyperbolic form on its section module $P$ with the graphs $x\mapsto(x,\pm g(x,-))$. An isometry $\Hyp(P)\cong\Hyp(Q)$ takes the positive summand to a positive bundle. Its projection to the positive copy of $Q$ is fibrewise injective, since its kernel lies in the negative summand. By inertia the two bundles have equal fibre dimensions, so the projection is an isomorphism. For an anti-isometry use the negative copy of $Q$. So the specialised form determines the bundle, even up to sign. \cref{L:cstar} below proves the same statement for every unital $C^*$-algebra.

\begin{corollary}\label{C:twofour}
The doubles $M=M(X)$ and $N=M(Y)$ in \cref{P:twostep} have fundamental group $\Gamma\times\Z$ and satisfy
\[
 M\#2(\HH)\cong N\#2(\HH),\qquad
 M\#(\HH)\not\simeq N\#(\HH).
\]
The diffeomorphism preserves orientation.
\end{corollary}

\begin{proof}
An equivalence after one stabilisation would identify $\Hyp(R^3)$ with $\Hyp(P\oplus R)$ by \cref{P:ringfour}. Projection to a definite summand would trivialise $E\oplus\eps\cong v^\perp$, contradicting \cref{L:bott}. \cref{P:twostep} gives the $3$-deformation after two sphere wedges and hence the stated diffeomorphism.
\end{proof}

\subsection{Recovering the module over a \texorpdfstring{$C^*$}{C*}-algebra}
Over a general $C^*$-algebra there is no bundle to look at, but the same inertia argument can be carried out with Hilbert module metrics.

\begin{lemma}\label{L:cstar}
Every element of a unital complex $C^*$-algebra $R$ is an integer sum of unitary units. For finite projective $R$-modules $P,Q$, an isometry $\Hyp(P)\cong\pm\Hyp(Q)$ implies $P\cong Q$. In particular, every stably finite unital complex $C^*$-algebra satisfies \textup{(R1)} and \textup{(R2)}.
\end{lemma}

\begin{proof}
Write an element as $a+ib$ with $a,b$ self-adjoint. Choose an integer $N>\|a\|$, put $x=a/(2N)$ and $u=x+i(1-x^2)^{1/2}$. Functional calculus gives $uu^*=u^*u=1$ and $a=N(u+u^*)$. Apply this to $b$ and multiply its unitary units by $i$.

Give each projective a Hilbert $R$-module metric by realising it as an orthogonal summand of a finite free module. Indeed, for an idempotent endomorphism $e$ replace the standard metric $g_0$ by $g_0(ex,ey)+g_0((1-e)x,(1-e)y)$. Its Gram operator is $e^*e+(1-e)^*(1-e)\geq\tfrac12 I$, so the positive square root identifies this metric with $g_0$. The metric identifies each orthogonal summand with its conjugate dual. Every map of such summands has an adjoint, obtained by extending by zero and taking the matrix adjoint. Normalise the two graphs of $\pm g$ by $1/\sqrt2$ to represent the forms by $J_P=\operatorname{diag}(1,-1)$ on $P\oplus P$ and $J_Q$ on $Q\oplus Q$. Interchanging the copies of $Q$ absorbs a sign. An isometry $T=\left(\begin{smallmatrix}a&b\\c&d\end{smallmatrix}\right)$ satisfies $T^*J_QT=J_P$ and $TJ_PT^*=J_Q$. The upper left entries give $a^*a=1+c^*c$ and $aa^*=1+bb^*$. Both are invertible, so $a:P\to Q$ has both a left and a right inverse.
\end{proof}

\begin{proof}[Proof of \cref{thm:double}]
Choose a stable trivialisation $P\oplus R^k\cong R^{r+k}$ with $k=d(P)$. \cref{P:ringfour} gives the forms, and \cref{lem:upper} together with the spin thickening gives an orientation-preserving diffeomorphism after $k$ stabilisations, so that $d(M,N)\le k$. Suppose that $M\#j(\HH)\simeq N\#j(\HH)$ for some $j<k$. Then the equivariant intersection forms of these manifolds are isometric up to sign over an automorphism of $G$, and hence so are those of $M\#(k-1)(\HH)$ and $N\#(k-1)(\HH)$, since each further stabilisation adds a hyperbolic plane to both. By \cref{P:ringfour} there is an isometry $\Hyp(P\oplus R^{k-1})\cong\Hyp(R^{r+k-1})$, and so $P\oplus R^{k-1}$ is free by \textup{(R2)}, contradicting $d(P)=k$. Hence $d_{\mathrm h}(M,N)\ge k$, and so $d_{\mathrm h}(M,N)=d(M,N)=k$.
\end{proof}

\begin{remark}\label{rem:Q-depends}\label{rem:forms}
(a) The form $\Qm_M(R,\alpha)$ is defined from the Hermitian $\Z G$-module $(\pi_2(M),\lambda_M)$ alone, and so its definition does not involve the $k$-invariant of $M$. By contrast, in \cref{sec:invariant} we had to pass from $R\otimes_{\Z G}\pi_2(X)$, which only depends on the module $\pi_2(X)$, to its image $\Si_X(R,\alpha)$ in order to see the $k$-invariant of $X$. For a closed $4$-manifold, dividing by the radical does this for us: the specialised form is pulled back from $b_M$ along $R\otimes_{\Z G}\pi_2(M)\to\Si_M(R,\alpha)$, and so the kernel of this map lies in its radical.

(b) Let $M$ and $N$ be as in \cref{thm:double}. The proof shows that the equivariant intersection forms of $M\#(k-1)(\HH)$ and $N\#(k-1)(\HH)$ are not isometric up to sign over any automorphism of $G$, whereas their second homotopy modules are isomorphic by \cref{P:ringfour}. So these manifolds are distinguished by their equivariant intersection forms.
\end{remark}

\section{Complex Stiefel manifolds}\label{sec:thresholds}

In this section we prove \cref{cor:bundles} and \cref{thm:main}.

\begin{proof}[Proof of \cref{cor:bundles}]
Let $T$ be the base of $E$, and write $R=C(T,\C)$ and $P=\Gamma(E)$ for the $R$-module of continuous sections of $E$. Swan's theorem identifies finite-rank bundles over compact Hausdorff spaces with finitely generated projective modules, and trivial bundles with free modules \cite{Sw62}. So $P\oplus R^k$ is free but $P\oplus R^{k-1}$ is not, that is, $P$ is stably free with $d(P)=k$. Its rank is the rank of $E$, which is at least one since $E\oplus\eps^{k-1}$ is not trivial. The ring $R$ is a commutative unital $C^*$-algebra, so it is stably finite, and it satisfies \textup{(R1)} and \textup{(R2)} by \cref{L:cstar}. The claim now follows from \cref{thm:transfer,thm:double}.
\end{proof}

\begin{remark}\label{rem:real}
The statement about $2$-complexes in \cref{cor:bundles} also holds for real vector bundles, with the same proof. Indeed, for a compact Hausdorff space $T$, the ring $C(T,\R)$ is commutative and it is generated by its units, since $f=(f+c)-c$ and $f+c$ is a unit for every constant $c>\|f\|$, and Swan's theorem also applies to real vector bundles \cite{Sw62}. For example, the tangent bundle of $S^2$ gives finite $2$-complexes $X$ and $Y$ with $d(X,Y)=1$.
\end{remark}

By \cref{cor:bundles}, all that is needed for \cref{thm:main} is a complex vector bundle over a compact Hausdorff space which becomes trivial after adding $k$ trivial lines but not after $k-1$.

The pair over $S^7$ came from two orthonormal vectors that admit no completion after forgetting the second. For general $k$ the tautological $k$-frame has the same property. (The $S^7$ example is not itself a member of the family below, since it uses the quaternionic structure $v\mapsto jv$ to produce its second vector.) Let $n=2k+1$ and let
\[
 T=V_k(\C^n)=\{(v_1,\ldots,v_k):
          \langle v_i,v_j\rangle=\delta_{ij}\}
\]
be the compact space of orthonormal $k$-frames. Define the rank $n-k$ bundle $E$ whose fibre is the orthogonal complement of the frame. Write $R=C(T,\C)$ and $P=\Gamma(E)$, its module of continuous sections. The frame gives explicitly
\begin{equation}\label{eq:frame-split}
 E\oplus\eps^k\cong\eps^n,
 \qquad P\oplus R^k\cong R^n.
\end{equation}

\begin{lemma}\label{lem:frame-threshold}
The module $P\oplus R^{k-1}$ is not free.
\end{lemma}

\begin{proof}
Suppose $E\oplus\eps^{k-1}$ were trivial. It identifies with the orthogonal complement $v_1^\perp$, using $v_2,\ldots,v_k$ for the trivial summand. A trivialisation, followed by continuous Gram--Schmidt orthonormalisation, would give a map $f:T\to U(n)$ whose first column is $v_1$. Thus $qf=p$, where $p:T\to S^{2n-1}$ and $q:U(n)\to S^{2n-1}$ are first-vector projections.

We use two classical calculations for unitary groups \cite[Chapter~III]{MT91}. With $\F_2$ coefficients,
\begin{equation}\label{eq:unitary-cohom}
 H^*(U(n);\F_2)=\Lambda(x_1,\ldots,x_n),
 \quad |x_j|=2j-1,
 \quad \Sq^{2s}x_j=\binom{j-1}{s}x_{j+s}
                       \pmod{\text{decomposables}}.
\end{equation}
The class $q^*u$, for the nonzero sphere class $u$, is nonzero and agrees with $x_n$ modulo decomposables. These normalisations can be obtained from transgression of the universal Chern classes. The binomial coefficient also follows by pulling back to the suspension of complex projective space and using the Cartan formula; this describes the formula on indecomposables.

The space $V_k(\C^n)$ is $2(n-k)$-connected. To check the connectivity, successively forget the last vector of a frame; the fibre is the sphere $S^{2(n-k)+1}$, and induction using the homotopy exact sequence starts from $V_1(\C^n)=S^{2n-1}$. In our case, $T$ is $(2k+2)$-connected. Thus $f^*x_{k+1}=0$, because that class has degree $2k+1$. Setting $j=k+1,s=k$ in \eqref{eq:unitary-cohom} and using naturality gives $f^*x_{2k+1}=0$ modulo the pullbacks of decomposables. Every such pullback is zero: the first possible positive cohomology degree of $T$ is $2k+3$, so a product of two positive-degree classes has degree at least $4k+6$, whereas the degree here is $4k+1$. The same observation applies to $q^*u-x_n$. Consequently
\[
 p^*u=f^*q^*u=0.
\]
But $p^*u\ne0$: composing $p$ with the frame projection $\pi:U(n)\to T$ gives $q$, and $q^*u\ne0$. This contradiction proves nontriviality of $E\oplus\eps^{k-1}$ and hence non-freeness of its section module.
\end{proof}

\begin{proof}[Proof of \cref{thm:main}]
By \eqref{eq:frame-split}, \cref{lem:frame-threshold} and Swan's theorem, $E\oplus\eps^k$ is trivial but $E\oplus\eps^{k-1}$ is not. So \cref{cor:bundles} gives finite $2$-complexes $X$ and $Y$ with $d(X,Y)=k$ whose doubles $M$ and $N$ satisfy $d(M,N)=d_{\mathrm h}(M,N)=k$, which are the conclusions of \cref{thm:main}. Concretely, a homotopy equivalence after $k-1$ stabilisations, of either the complexes or the doubles, would trivialise $E\oplus\eps^{k-1}$. The common fundamental group is $\Gamma\times\Z$, with $\Gamma$ a torsion-free HNN extension of a free group (\cref{lem:cores}), and the product of the aspherical presentation $2$-complex of $\Gamma$ with a circle is a finite $3$-dimensional classifying space.
\end{proof}

For comparison with \cref{sec:example}, take $k=2$ and $n=5$. The complement has rank three over $V_2(\C^5)$. It becomes trivial after two trivial lines, but not after one. The cohomology calculation reduces to $\Sq^4x_3=x_5$ modulo decomposables: a hypothetical completion would kill the degree-five class on a six-connected space and hence kill the nonzero degree-nine first-vector class. The resulting $X_2,Y_2$ have free second homotopy modules of rank five, and their relators are given by the general entry words and \eqref{eq:common}--\eqref{eq:Cprime}, with no special tricks needed.

\appendix
\renewcommand{\thesubsection}{\thesection\arabic{subsection}}
\renewcommand{\thetheorem}{\thesection\arabic{theorem}}
\renewcommand{\theequation}{\thesection\arabic{equation}}
\section{The condition \textup{(R1)}}\label{sec:conditions}

We show that the hypothesis that $R$ is generated by its units cannot be dropped from \cref{thm:transfer}, but that it is not needed for the statement about stabilisation depth when $R$ is commutative. Consider
\begin{equation}\label{eq:quadric}
 R=\C[x_1,x_2,x_3,y_1,y_2,y_3]/(x_1y_1+x_2y_2+x_3y_3-1),
 \quad P=\ker\bigl((x_1,x_2,x_3):R^3\to R\bigr).
\end{equation}
The column $(y_1,y_2,y_3)^t$ splits the row, so $P\oplus R\cong R^3$. The classical unimodular-row obstruction shows that $P$ is not free; see \cite[Theorem~1.1]{SwMKN} and the sources discussed there, including \cite{Su77}. This particular non-freeness also follows from \cref{lem:frame-threshold} with $k=1$: extend scalars to $C(S^5,\C)$ by $x_i(v)=\overline{v_i}$ and $y_i(v)=v_i$. The split kernel becomes the orthogonal complement of $v$.

\begin{proposition}\label{prop:scalar-failure}
For the ring in \eqref{eq:quadric}, every spherical image module $\Si_X(R,\alpha)$ of a finite $2$-complex is free. In particular it cannot be isomorphic to $P$.
\end{proposition}

\begin{proof}
Filter $R$ by total degree. Its associated graded ring is $\C[x_i,y_i]/(\sum_i x_i y_i)$. The quadratic polynomial is irreducible: a reducible homogeneous quadratic over $\C$ is a product of linear forms and has associated symmetric-matrix rank at most two, whereas this one has rank six. Hence the associated graded ring is a domain. Degrees of nonzero products in $R$ therefore add. If $ab=1$, both have degree zero, proving $R^\times=\C^\times$.

Every group element must map under $\alpha$ to a unit, so $\alpha$ factors as $\Z[\pi_1(X)]\xrightarrow{\alpha_0}\C\to R$. The extension $\C\to R$ is flat. Applying it to the map defining the spherical image preserves its image, giving
\[
 \Si_X(R,\alpha)\cong R\otimes_\C\Si_X(\C,\alpha_0).
\]
The vector space on the right has finite dimension, being a subspace of the finite-dimensional cellular $2$-chain space. Its extension to $R$ is free.
\end{proof}

So the conclusion of \cref{thm:transfer} fails for this ring, which is commutative, and hence stably finite, but is not generated by its units.

However, if one only asks for $2$-complexes of the same stabilisation depth, then no condition is needed on a commutative ring: we can enlarge the ring so that the relevant matrix entries become sums of units, without changing the stabilisation depth of the module. The input is the monic inversion theorem of Quillen, following Horrocks \cite{Ho64, Qu76} (see also \cite[Chapters~IV and~V]{La06}): if $R$ is a commutative ring, $N$ is a finitely generated projective $R[t]$-module and $N_f$ is free for some monic polynomial $f\in R[t]$, then $N$ is free.

\begin{proposition}\label{prop:monic}
Let $R$ be a commutative ring, and let $P$ be a stably free $R$-module of rank $r\ge1$ and stabilisation depth $k\ge1$. Then there exist a commutative ring $R'$ containing $R$, finite $2$-complexes $X$ and $Y$ with the same fundamental group $G$, and a ring homomorphism $\alpha:\Z G\to R'$, such that
\[
 \Si_X(R',\alpha)\cong(R')^r \quad\text{and}\quad \Si_Y(R',\alpha)\cong R'\otimes_RP.
\]
Moreover, $d(X,Y)=d(R'\otimes_RP)=k$.
\end{proposition}

\begin{proof}
Choose a stable trivialisation $P\oplus R^k\cong R^{r+k}$, with matrices $A$ and $B$ as in \eqref{eq:intro-split}, and let $\mathcal C$ be the finite set of their entries. Put
\[
 f(t)=t\prod_{c\in\mathcal C}(t+c)\in R[t],\qquad R'=R[t]_f.
\]
Since $f$ is monic, it is not a zero divisor in $R[t]$, and so $R\subseteq R[t]\subseteq R'$. Each factor of $f$ is a unit in $R'$, and so each $c=(t+c)-t$ in $\mathcal C$ is a difference of units in $R'$. Hence the construction of \cref{sec:pair,sec:transfer} applies over $R'$ to the stable trivialisation of $R'\otimes_RP$ given by $A$ and $B$ (see \cref{rem:finite-entries}). It gives $X$ and $Y$ with the stated spherical image modules, and $d(X,Y)\le k$ by \cref{lem:upper}. Since $R'$ is commutative, it is stably finite, and so $d(X,Y)\ge d(R'\otimes_RP)$ by \cref{prop:obstruction}.

It remains to show that $d(R'\otimes_RP)\ge k$. Suppose that $(R'\otimes_RP)\oplus(R')^m$ is free, and let $N=R[t]\otimes_R(P\oplus R^m)$. Then $N_f$ is free, and so $N$ is free by the monic inversion theorem. Setting $t=0$ shows that $P\oplus R^m$ is free, and hence $m\ge k$.
\end{proof}

For example, let $n=2k+1$ and consider the finitely presented commutative ring
\[
 R_k=\Z[x_{ij},y_{ji}]/(\text{entries of }AB-I_k),
 \qquad A=(x_{ij})\in M_{k,n}(R_k),\quad B=(y_{ji})\in M_{n,k}(R_k),
\]
together with the stably free module $P_k=\ker(\cdot B)$, so that $P_k\oplus R_k^k\cong R_k^n$. Universal stably free modules of this kind were studied by Raynaud \cite{Ra68}. Let $T=V_k(\C^n)$ and $E$ be as in \cref{sec:thresholds}, and let $F$ be the $k\times n$ matrix over $C(T,\C)$ whose rows are the vectors of the tautological frame, so that $FF^*=I_k$. The ring homomorphism $R_k\to C(T,\C)$ which sends $A$ to $F$ and $B$ to $F^*$ takes $P_k$ to $\Gamma(E)$, and so $P_k\oplus R_k^{k-1}$ is not free by \cref{lem:frame-threshold}. Hence $d(P_k)=k$, and \cref{prop:monic} gives finite $2$-complexes of stabilisation depth $k$ whose coefficient ring is a finitely presented commutative ring.

\bibliographystyle{amsalpha}
\bibliography{biblio}

\newcommand{\etalchar}[1]{$^{#1}$}
\providecommand{\bysame}{\leavevmode\hbox to3em{\hrulefill}\thinspace}
\providecommand{\MR}{\relax\ifhmode\unskip\space\fi MR }
\providecommand{\MRhref}[2]{%
  \href{http://www.ams.org/mathscinet-getitem?mr=#1}{#2}
}
\providecommand{\href}[2]{#2}
\begin{thebibliography}{BBMN26}

\bibitem[BBMN26]{BBMN26}
Laurent Bartholdi, Martin~R. Bridson, Roman Mikhailov, and John Nicholson, \emph{Two-generator presentations with a relation gap}, 2026, Preprint, arXiv:2610.23637.

\bibitem[BCD{\etalchar{+}}21]{BCD+21}
Jonathan Bowden, Diarmuid Crowley, Jim Davis, Stefan Friedl, Carmen Rovi, and Stephan Tillmann, \emph{Open problems in the topology of manifolds}, 2019--20 {MATRIX} annals, MATRIX Book Ser., vol.~4, Springer, Cham, [2021] \copyright 2021, pp.~647--659.

\bibitem[BFF24]{BF24}
Henry Bradford and Francesco Fournier-Facio, \emph{Hopfian wreath products and the stable finiteness conjecture}, Math. Z. \textbf{308} (2024), no.~4, Paper No. 58, 28.

\bibitem[Bot58]{Bo58}
Raoul Bott, \emph{The space of loops on a {L}ie group}, Michigan Math. J. \textbf{5} (1958), 35--61.

\bibitem[Bro79]{Br79a}
Wesley~J. Browning, \emph{Homotopy types of certain finite {CW}-complexes with finite fundamental group}, Ph.D. thesis, Cornell University, 1979.

\bibitem[Bro82]{Br82}
Kenneth~S. Brown, \emph{Cohomology of groups}, Graduate Texts in Mathematics, vol.~87, Springer-Verlag, New York-Berlin, 1982.

\bibitem[CCPS23]{CCPS23}
Anthony Conway, Diarmuid Crowley, Mark Powell, and Joerg Sixt, \emph{Simply connected manifolds with large homotopy stable classes}, J. Aust. Math. Soc. \textbf{115} (2023), 172--203.

\bibitem[CCPS25]{CCPS25}
\bysame, \emph{Stably diffeomorphic manifolds and the realisation of modified surgery obstructions}, 2025, To appear in M\'em. Soc. Math. Fr., arXiv:2109.05632.

\bibitem[Coh73]{Co73}
Marshall~M. Cohen, \emph{A course in simple-homotopy theory}, Graduate Texts in Mathematics, Vol. 10, Springer-Verlag, New York-Berlin, 1973.

\bibitem[Dun76]{Du76}
M.~J. Dunwoody, \emph{The homotopy type of a two-dimensional complex}, Bull. London Math. Soc. \textbf{8} (1976), no.~3, 282--285.

\bibitem[Dye79]{Dy79}
Micheal Dyer, \emph{Trees of homotopy types of {$(\pi ,\,m)$}-complexes}, Homological group theory ({P}roc. {S}ympos., {D}urham, 1977), London Math. Soc. Lecture Note Ser., vol.~36, Cambridge Univ. Press, Cambridge-New York, 1979, pp.~251--254.

\bibitem[Eva14]{Ev14}
Martin~J. Evans, \emph{Relation modules of infinite groups, {II}}, Cent. Eur. J. Math. \textbf{12} (2014), no.~3, 436--444.

\bibitem[Fox53]{Fox53}
Ralph~H. Fox, \emph{Free differential calculus. {I}. {D}erivation in the free group ring}, Ann. of Math. (2) \textbf{57} (1953), 547--560.

\bibitem[Gom84]{Go84}
Robert~E. Gompf, \emph{Stable diffeomorphism of compact {$4$}-manifolds}, Topology Appl. \textbf{18} (1984), no.~2-3, 115--120.

\bibitem[HAMS93]{HAMS93}
Cynthia Hog-Angeloni, Wolfgang Metzler, and Allan~J. Sieradski (eds.), \emph{Two-dimensional homotopy and combinatorial group theory}, London Mathematical Society Lecture Note Series, vol. 197, Cambridge University Press, Cambridge, 1993.

\bibitem[Hat02]{Ha02}
Allen Hatcher, \emph{Algebraic topology}, Cambridge University Press, Cambridge, 2002.

\bibitem[HK93]{HK93a}
Ian Hambleton and Matthias Kreck, \emph{Cancellation of lattices and finite two-complexes}, J. Reine Angew. Math. \textbf{442} (1993), 91--109.

\bibitem[HN25]{HN25}
Tommy Hofmann and John Nicholson, \emph{Swan modules and homotopy types after a single stabilisation}, 2025, Preprint, arXiv:2507.21975.

\bibitem[HN26a]{HN26a}
Ian Hambleton and John Nicholson, \emph{Four-manifolds, two-complexes and the quadratic bias invariant}, Adv. Math. \textbf{486} (2026), Paper No. 110728, 69.

\bibitem[HN26b]{HN26b}
Tommy Hofmann and John Nicholson, \emph{Second homotopy modules and infinite homotopy stable classes of four-manifolds}, 2026, Preprint, arXiv:2611.31642.

\bibitem[Hor64]{Ho64}
G.~Horrocks, \emph{Projective modules over an extension of a local ring}, Proc. London Math. Soc. (3) \textbf{14} (1964), 714--718.

\bibitem[IBKR26]{K3}
R.~\.{I}nan\c{c} Baykur, Robion~C. Kirby, and Daniel Ruberman (eds.), \emph{K3---a new problem list in low-dimensional topology}, Mathematical Surveys and Monographs, vol. 295, American Mathematical Society, Providence, RI, [2026] \copyright 2026.

\bibitem[Joh03]{Jo03}
F.~E.~A. Johnson, \emph{Stable modules and the {$D(2)$}-problem}, London Mathematical Society Lecture Note Series, vol. 301, Cambridge University Press, Cambridge, 2003.

\bibitem[Kap72]{Ka72}
Irving Kaplansky, \emph{Fields and rings}, second ed., Chicago Lectures in Mathematics, University of Chicago Press, Chicago, Ill.-London, 1972.

\bibitem[KMN22]{KMN22}
Yuya Koda, Bruno Martelli, and Hironobu Naoe, \emph{Four-manifolds with shadow-complexity one}, Ann. Fac. Sci. Toulouse Math. (6) \textbf{31} (2022), no.~4, 1111--1212.

\bibitem[KNV25]{KNV25}
Daniel Kasprowski, John Nicholson, and Simona Vesel\'{a}, \emph{Stable equivalence relations on 4-manifolds}, Proc. Lond. Math. Soc. (3) \textbf{131} (2025), no.~5, Paper No. e70101, 37.

\bibitem[Kre16]{Kr16}
Matthias Kreck, \emph{Thoughts about a good classification of manifolds}, Proceedings of the {G}\"{o}kova {G}eometry-{T}opology {C}onference 2015, G\"{o}kova Geometry/Topology Conference (GGT), G\"{o}kova, 2016, pp.~187--201.

\bibitem[KS84]{KS84}
M.~Kreck and J.~A. Schafer, \emph{Classification and stable classification of manifolds: some examples}, Comment. Math. Helv. \textbf{59} (1984), no.~1, 12--38.

\bibitem[Lam99]{La99}
T.~Y. Lam, \emph{Lectures on modules and rings}, Graduate Texts in Mathematics, vol. 189, Springer-Verlag, New York, 1999.

\bibitem[Lam06]{La06}
\bysame, \emph{Serre's problem on projective modules}, Springer Monographs in Mathematics, Springer-Verlag, Berlin, 2006.

\bibitem[LS77]{LS77}
Roger~C. Lyndon and Paul~E. Schupp, \emph{Combinatorial group theory}, Ergebnisse der Mathematik und ihrer Grenzgebiete [Results in Mathematics and Related Areas], Band 89, Springer-Verlag, Berlin-New York, 1977.

\bibitem[Lus93]{Lu93}
Martin Lustig, \emph{Infinitely many pairwise homotopy inequivalent {$2$}-complexes {$K_i$} with fixed {$\pi_1K_i$} and {$\chi(K_i)$}}, J. Pure Appl. Algebra \textbf{88} (1993), no.~1-3, 173--175.

\bibitem[Mar11]{Ma11}
Bruno Martelli, \emph{Four-manifolds with shadow-complexity zero}, Int. Math. Res. Not. IMRN (2011), no.~6, 1268--1351.

\bibitem[Met76]{Me76}
Wolfgang Metzler, \emph{\"{U}ber den {H}omotopietyp zweidimensionaler {$CW$}-{K}omplexe und {E}lementartransformationen bei {D}arstellungen von {G}ruppen durch {E}rzeugende und definierende {R}elationen}, J. Reine Angew. Math. \textbf{285} (1976), 7--23.

\bibitem[MT91]{MT91}
Mamoru Mimura and Hirosi Toda, \emph{Topology of {L}ie groups. {I}, {II}}, Translations of Mathematical Monographs, vol.~91, American Mathematical Society, Providence, RI, 1991, Translated from the 1978 Japanese edition by the authors.

\bibitem[MW50]{MW50}
Saunders MacLane and J.~H.~C. Whitehead, \emph{On the {$3$}-type of a complex}, Proc. Nat. Acad. Sci. U.S.A. \textbf{36} (1950), 41--48.

\bibitem[Nic26]{Ni26}
John Nicholson, \emph{Stably free modules and the unstable classification of 2-complexes}, Math. Ann. \textbf{394} (2026), no.~3, Paper No. 66, 41.

\bibitem[{Ope}26]{Op26}
{OpenAI}, \emph{A counterexample to {W}all's {$D(2)$} problem}, 2026, \url{https://github.com/openai/math/blob/main/preprints/A-Counterexample-to-Walls-D2-Problem-October-6-2026/wall-d2-counterexample.pdf}.

\bibitem[Pow26]{Po26}
Mark Powell, \emph{C.{T}.{C}. {W}all's 1964 articles on 4-manifolds}, J. Lond. Math. Soc. (2) \textbf{113} (2026), no.~1, Paper No. e70384, 15.

\bibitem[Qui76]{Qu76}
Daniel Quillen, \emph{Projective modules over polynomial rings}, Invent. Math. \textbf{36} (1976), 167--171.

\bibitem[Ray68]{Ra68}
Mich\`ele Raynaud, \emph{Modules projectifs universels}, Invent. Math. \textbf{6} (1968), 1--26.

\bibitem[Sus77]{Su77}
A.~A. Suslin, \emph{On stably free modules}, Math. USSR-Sb. \textbf{31} (1977), no.~4, 479--491, Russian original: Mat. Sb. (N.S.) 102(144) (1977), no. 4, 537--550, 632.

\bibitem[Swa]{SwMKN}
Richard~G. Swan, \emph{On a theorem of {M}ohan {K}umar and {N}ori}, Unpublished note, available at \url{https://www.math.uchicago.edu/~swan/MKN.pdf}.

\bibitem[Swa62]{Sw62}
\bysame, \emph{Vector bundles and projective modules}, Trans. Amer. Math. Soc. \textbf{105} (1962), 264--277.

\bibitem[Wal64]{Wa64}
C.~T.~C. Wall, \emph{On simply-connected {$4$}-manifolds}, J. London Math. Soc. \textbf{39} (1964), 141--149.

\bibitem[Wal79]{Wa79}
\bysame, \emph{List of problems}, Homological group theory ({P}roc. {S}ympos., {D}urham, 1977), London Math. Soc. Lecture Note Ser., vol.~36, Cambridge Univ. Press, Cambridge-New York, 1979, pp.~369--394.

\bibitem[Wal99]{Wa99}
\bysame, \emph{Surgery on compact manifolds}, second ed., Mathematical Surveys and Monographs, vol.~69, American Mathematical Society, Providence, RI, 1999, Edited and with a foreword by A. A. Ranicki.

\bibitem[Whi39]{Wh39}
J.~H.~C. Whitehead, \emph{Simplicial spaces, nuclei and {$m$}-groups}, Proc. London Math. Soc. (2) \textbf{45} (1939), 243--327.

\end{thebibliography}
\end{document}